\documentclass[11pt,a4paper]{amsart}
\usepackage[utf8]{inputenc}
\usepackage[T1]{fontenc}
\usepackage{lmodern}
\usepackage{amssymb,mathtools}
\usepackage{booktabs,array,tabularx,multirow}
\usepackage{graphicx}
\usepackage{microtype}
\newcolumntype{L}{>{\raggedright\arraybackslash}X}
\usepackage{enumitem}
\usepackage{thmtools,thm-restate}
\usepackage[dvipsnames]{xcolor}
\usepackage[colorlinks=true,linkcolor=NavyBlue,citecolor=ForestGreen,urlcolor=NavyBlue]{hyperref}
\usepackage[capitalise,nameinlink]{cleveref}

\newtheorem{theorem}{Theorem}[section]
\newtheorem{proposition}[theorem]{Proposition}
\newtheorem{lemma}[theorem]{Lemma}

\theoremstyle{definition}

\theoremstyle{remark}
\newtheorem{remark}[theorem]{Remark}
\newtheorem{question}[theorem]{Open question}
\crefname{question}{Open question}{Open questions}

\newcommand{\PP}{\mathbb{P}}
\newcommand{\E}{\mathbb{E}}
\newcommand{\Z}{\mathbb{Z}}
\newcommand{\R}{\mathbb{R}}
\newcommand{\1}{\mathbf{1}}
\newcommand{\eps}{\varepsilon}
\newcommand{\cvlaw}{\xrightarrow{\ \mathcal L\ }}
\numberwithin{equation}{section}
\makeatletter
\renewcommand\paragraph{\@startsection{paragraph}{4}{\z@}{0.8\baselineskip plus 2pt minus 1pt}{-0.5em}{\normalfont\itshape}}
\makeatother

\title[Escape times of the elephant random walk]{Escape times of the elephant random walk:\\ moments, the critical constant,\\ and the density of the limit at the origin}

\author{Hanene Mohamed}
\address{MODAL'X, Univ.\ Paris Nanterre, F-92000 Nanterre, France}
\email{hanene.mohamed@parisnanterre.fr}

\date{\today}

\begin{document}

\begin{abstract}
The elephant random walk is a random walk on the integers with complete memory: at each step it picks one of its past steps uniformly at random and repeats it with probability $p$, or reverses it otherwise. It is diffusive for $p<3/4$, critical at $p=3/4$ and superdiffusive for $p>3/4$. We study the time it needs to leave a symmetric interval of half-width $N$ in the critical and superdiffusive regimes, complementing recent works of André and Zuaznábar, of Ramírez-González and Machado, and of Qin, which determined its limit laws and the order of its mean. In the superdiffusive regime we express the leading constant through the density at the origin of the almost sure limit of the rescaled walk. This yields an explicit limit profile for the probability of staying in the interval up to time of order $N^2$, and a fast numerical method for that density. We determine the asymptotics of all positive moments of the escape time, which change form at a threshold order where a logarithmic factor appears, and we obtain sharp bounds on the survival probability over the whole intermediate range of times. At the critical point we determine the limit profile of the survival probability on the time scale $N^2$, and the asymptotics of all positive moments; in particular the mean escape time is asymptotic to $\kappa N^2/\sqrt{\log N}$, with an explicit constant $\kappa$ whose numerical value is about $1.023$. The proofs combine local limit theorems, an explicit sub-solution of the killed Kolmogorov equation, and a restart argument: an invariance principle from a macroscopic time, a time-reversal identity for the limiting diffusion, and a direct control of the paths that leave the interval and come back. Exact numerical computations support all results.
\end{abstract}

\maketitle
\tableofcontents

\section{Introduction}\label{sec:intro}

\subsection{The model}
The elephant random walk (ERW) was introduced by Schütz and Trimper~\cite{ST04}. Let $p\in(0,1)$ and $q\in[0,1]$. The first step $X_1$ equals $+1$ with probability $q$ and $-1$ otherwise. For $n\ge1$, given $X_1,\dots,X_n$, an index $U_n$ is drawn uniformly in $\{1,\dots,n\}$ and $X_{n+1}=X_{U_n}$ with probability $p$, $X_{n+1}=-X_{U_n}$ otherwise; $S_n=X_1+\dots+X_n$. We write $a:=2p-1$. The walk is diffusive for $a<1/2$, critical for $a=1/2$ and superdiffusive for $a>1/2$~\cite{Ber18,BB16,CGS17a,CGS17b,KT19}; in the last case $S_n/n^a\to W$ almost surely, and $W$ has a positive, bounded, smooth density $f_{q,a}$~\cite{GLR26,GLRS25}, with $f_{q,a}(0)=f_a(0)$ independent of $q$. For $N\ge1$ let
\[
\tau_N:=\inf\{n\ge1:\ |S_n|=N\}
\]
be the escape time from $\{-N+1,\dots,N-1\}$. Its law does not depend on $q$ (\cref{lem:symmetry}; this was also observed in~\cite{CGP26}). This is the gambler's ruin problem for the ERW. For the simple random walk ($p=1/2$), $\E[\tau_N]=N^2$ and $\tau_N/N^2$ converges in law to the exit time $T$ of a Brownian motion from $(-1,1)$.

\subsection{Related work}\label{sec:related}

\paragraph{The ERW and its relatives.} The ERW was introduced in physics as a solvable model of anomalous diffusion~\cite{ST04}. Its mathematical study rests on three exact representations: as a Pólya-type urn~\cite{BB16}, as bond percolation on a random recursive tree~\cite{Kur16}, and through the martingale $S_n/A_n$ with an explicit normalisation $A_n$~\cite{Ber18,CGS17a,CGS17b}. These give laws of large numbers, central limit theorems and invariance principles in the three regimes~\cite{BB16,Ber18,CGS17a,CGS17b,CP21}, Gaussian fluctuations around the superdiffusive limit~\cite{KT19}, results for the centre of mass~\cite{BL21}, multidimensional versions~\cite{BL19,Ber22,Qin25}, and stable functional limits for rescaled walks~\cite{Tok26}. Many variants have been studied, among them walks with restricted memory~\cite{GS21} or with stops~\cite{Bercu22}, and a general class of walks with reinforced memory~\cite{Baur20}. The ERW is also the simplest step-reinforced random walk~\cite{Bertoin20,Bertoin21,Bertoin24,BRO22}. In the diffusive regime its scaling limit is the noise reinforced Brownian motion~\cite{BB16,Bertoin20}, the centred Gaussian process with covariance $(1-2a)^{-1}t^as^{1-a}$, $s\le t$. The diffusion $dX_s=\frac asX_s\,ds+dB_s$ that appears in this paper is the same process when started from $0$, and we use it for all $a$. For reinforced processes in general we refer to the survey~\cite{Pem07}. Two interacting elephants were introduced in~\cite{AQ26}, and the first separation time of the pair was studied in~\cite{ASS26}; this question motivated the present work (\cref{q:interacting}).

\paragraph{The limit law and local limit theorems.} In the superdiffusive regime the almost sure limit $W$ is not Gaussian. Its density was shown to be positive, bounded and smooth through a fixed-point equation~\cite{GLR26}, its tails were determined in~\cite{GLRS25}, and its shape near the origin was studied in~\cite{Pem26}. A superdiffusive local limit theorem, at the scale $n^a$, was proved by Trinas and Valle~\cite{TV26}. In the diffusive and critical regimes, Cramér-type moderate deviations were obtained in~\cite{FHM21}, and a local limit theorem with optimal rates by Murahara and Tokumitsu~\cite{MT26}, who also point out a gap in the local estimate of~\cite{FHM21} (\cref{rem:FHM}).

\paragraph{Path properties.} Bertoin~\cite{Bertoin22} counted the zeros of the ERW, Fang~\cite{Fang24} studied the returns to the origin of the critical walk, and Trinas~\cite{Tri26} the last return in the superdiffusive regime, whose constant also involves the density of $W$ at the origin. Recurrence and transience of the multidimensional walk were settled by Qin~\cite{Qin25}. Iba and Tokumitsu~\cite{IT26} conditioned the walk to avoid zero, and Iba~\cite{Iba26} treated time-inhomogeneous chains conditioned to survive, including the ERW killed outside an interval.

\paragraph{First passage for processes with memory.} First-passage and persistence problems are notoriously hard for non-Markovian processes; see the surveys~\cite{BMS13} in physics and~\cite{AS15} in mathematics. In physics, Keshet and Hod~\cite{KH05} studied the survival of history-dependent walks of this type in the presence of one absorbing wall. The ERW is special because, although its steps depend on the whole past, its position $(S_n)$ is a time-inhomogeneous Markov chain (\cref{sec:prelim}). All our arguments use this fact.

\paragraph{Escape times.} For the simple random walk, the escape time from an interval is the duration of the classical gambler's ruin problem. Since $\tau_N>n$ if and only if $\max_{k\le n}|S_k|<N$, its law is also that of the running maximum of $|S_n|$, and $\PP(\tau_N>n)$ is the probability that the whole path stays in a small ball. For walks with memory such quantities are much harder to obtain, because first-step analysis and the reflection principle use the Markov property of the walk itself. The gambler's ruin problem for correlated random walks, where each step depends on the previous one (an ERW remembering only its last step~\cite{GS21}), goes back to the 1950s; see~\cite{Poz25} for a recent martingale treatment and references. First passage in an interval for non-Markovian processes is also studied in physics, for instance for fractional Brownian motion~\cite{Wie19}; see also the review~\cite{BGLV24}. For the ERW, the escape time is moreover a building block for other questions: cover times and ranges~\cite{Qin26}, frog models with elephant particles~\cite{RM26}, the separation of interacting elephants~\cite{ASS26}, and walks conditioned to survive~\cite{Iba26}. To our knowledge, before 2026 it had been considered only in physics, with one absorbing wall~\cite{KH05}. It has been studied intensively in 2026:
\begin{itemize}[leftmargin=*]
\item André and Zuaznábar~\cite{AZ26}: for $p<3/4$, two-sided bounds of the form $\PP(\tau_N>t)\asymp e^{-\Theta(t/N^2)}$, the upper bound holding for every $p<1$, and $\E[\tau_N]\sim\theta_pN^2$ for a constant $\theta_p$.
\item Coletti, de Mattos Grisi and Papageorgiou~\cite{CGP26}: two-sided exponential bounds on the scale $N^{-2}$ for a Poissonised ERW, for every $p$ and $t\ge TN^3$.
\item Ramírez-González and Machado~\cite{RM26}, motivated by a frog model: the limit laws of $\tau_N$ in all regimes, namely $\tau_N/N^2\cvlaw T_p$ for $p<3/4$, where $T_p$ is the exit time from $(-1,1)$ of the noise reinforced Brownian motion; $\tau_N/b_N\cvlaw|G|^{-2}$ at $p=3/4$, with $b_N\sim N^2/(2\log N)$ and $G$ a standard Gaussian variable; and $\tau_N/N^{1/a}\to|W|^{-1/a}$ almost surely for $p>3/4$, together with bounds on negative moments.
\item Qin~\cite{Qin26}, in a study of cover times: for $p>3/4$, $\E[\tau_N]\sim C_{\rm exit}N^{3-2a}$ for a constant $C_{\rm exit}>0$, and the scaling limit $N^{2a-1}\PP(\tau_N>\lfloor tN^2\rfloor)\to\mathcal H_a(t)$, by a change of measure to the walk with parameter $1-a$; for $p=3/4$, $\E[\tau_N]\asymp N^2/\sqrt{\log N}$.
\end{itemize}
Thus the order of the mean is known in every regime, but in the critical and superdiffusive regimes the constants, the moments of other orders and the shape of the tail on intermediate time scales were open. In these regimes the mean is not given by the limit law, because $\E[|G|^{-2}]=\E[|W|^{-1/a}]=\infty$; it is dominated by the rare paths that stay in the interval up to the diffusive time scale $N^2$.

\paragraph{Related techniques.} Our restart method (item~5 in \cref{sec:adds}, developed in \cref{sec:restart}) is new for the ERW, but its first two steps have counterparts in the theory of random walks conditioned to stay in a domain, a different setting in which the technical mechanisms are similar. First, we let the walk run up to a macroscopic time $\eps N^2$, at which an unrestricted local limit theorem describes its law, and we approximate it afterwards by a Gaussian process. Denisov and Wachtel~\cite{DW15} use a similar decomposition for random walks in cones: to obtain exact asymptotics of the exit time they wait until the walk is at distance at least $n^{1/2-\eps}$ from the boundary and only then couple it with Brownian motion~\cite[Sect.~1.7 and~(26)]{DW15}, and they prove local limit theorems for the killed walk by combining these integral theorems with classical local theorems for the unrestricted walk~\cite[Sect.~6]{DW15}. Denisov, Sakhanenko and Wachtel~\cite{DSW18} study first passage over moving boundaries for walks with independent but not identically distributed increments, under the Lindeberg condition; in our setting $\tau_N$ is the exit time of the martingale $S_n/A_n$, whose increments are not identically distributed (nor independent), from the shrinking interval $(-N/A_n,N/A_n)$. Second, we turn forward survival probabilities into the backward profile $h_a$ by reversing time under Lebesgue measure, which is invariant for the Brownian motion obtained from the diffusion $dX_s=\frac asX_s\,ds+dB_s$ by a scaling and a deterministic time change (\cref{lem:duality}). In~\cite{DW15} time reversal gives the local theorem at a fixed endpoint $y$: the path is split at time $\lfloor n/2\rfloor$ and the second half is reversed, which produces the harmonic function $V'$ of the walk $-S$~\cite[Lemma~28 and Thm.~6]{DW15}. Closer to our use, Jacob~\cite{Jac10} starts from the fact that Lebesgue measure on $\R^2$ is invariant for the Kolmogorov process (Brownian motion together with its integral) and proves a duality under this measure: the time-reversed process, with the sign of the velocity changed, has the same law~\cite[Lemma~1 and Cor.~1]{Jac10}. This identity is used there to build the stationary process and its stationary excursion measure in the sense of Pitman. In our case no change of sign is needed, because Brownian motion under Lebesgue measure is reversible. Third, we show that the paths that leave the interval before time $\eps N^2$ and are back inside at that time carry negligible mass (\cref{prop:returned}). Here the outward drift helps: exits long before $\eps N^2$ are suppressed by a martingale deviation bound, and the remaining ones come back only to a small depth, from which survival is controlled by comparison with the simple random walk. This step uses the specific outward drift of the ERW. The differences with the works above are the following. The ERW is a Markov chain whose drift $aS_n/n$ depends on its position and on time, so the limit is a time-inhomogeneous diffusion rather than Brownian motion. The domain is a fixed interval $(-N,N)$, not a cone or a half-line. And in the critical and superdiffusive regimes the walk typically leaves the interval long before time $N^2$, so the paths that matter have vanishing probability, and they are controlled through Lebesgue-type averages over the position at time $\eps N^2$.

\subsection{Contribution}\label{sec:adds}
The works listed in \cref{sec:related} leave the following picture. In the diffusive regime it is essentially complete: limit law and mean~\cite{AZ26,RM26}, and exponential bounds on the tail~\cite{AZ26,CGP26}. In the critical and superdiffusive regimes, the limit law at the typical scale is due to Ramírez-González and Machado~\cite{RM26}. Qin~\cite{Qin26}, for whom the escape time is a tool for the study of cover times, obtains the order of the mean in both regimes and, for $1/2<a<1$, its first-order asymptotics and a scaling limit, through a change of measure~\cite[Props.~3.1, 3.7, 3.8]{Qin26}. Our results complement these works. They are closest to Qin's, since they identify or sharpen several of his objects: the constant $c_a$ and the limit $\mathcal H_a$ of his change of measure, and the order $N^2/\sqrt{\log N}$ of the critical mean. Our main methodological contribution is a restart method at a macroscopic time (item~5 below).

Qin's argument rests on the integrable domination
\[
N^{2a-1}\PP(\tau_N>tN^2)\le Ct^{-a}\qquad\text{near }t=0
\]
\cite[Lemmas~3.2, 3.4]{Qin26}. It identifies the leading order of the mean, but it neither identifies the constant in terms of the walk itself nor reaches the moments $\E[\tau_N^r]$ with $r\le a$, for which $rt^{r-1}\cdot t^{-a}$ is not integrable at $0$; at $a=1/2$ the change of measure degenerates and only the order of the mean is obtained. Our results fill these gaps.

\paragraph{1. The constant.} Qin's limit $\mathcal H_a$~\cite[Prop.~3.8]{Qin26} involves a constant $c_a$ coming from his change of measure: it is the mean of the almost sure limit of an explicit functional of the walk with parameter $1-a$~\cite[Prop.~3.7]{Qin26} (see also \cref{sec:identity}). We prove (\cref{thm:identity})
\[
f_a(0)=c_a\sqrt{\frac{2a-1}{2\pi}} .
\]
Combined with a Gaussian-bridge identity (\cref{lem:bridge}), this gives
\[
\mathcal H_a=f_a(0)\,\Gamma_a,\qquad\Gamma_a(t)=t^{-a}\int_{-1}^1h_a(t,x)\,dx,
\]
where $h_a(t,x)$ is the probability that the process $dX_s=\frac asX_sds+dB_s$, conditioned on $X_t=x$, stays in $(-1,1)$ on $(0,t]$. Hence the constant in Qin's asymptotics $\E[\tau_N]\sim C_{\rm exit}N^{3-2a}$~\cite[Prop.~3.1]{Qin26} is $C_{\rm exit}=f_a(0)J_a$, with $J_a=\int_0^\infty\Gamma_a$, and all moments of order $r>a$ have explicit constants (\cref{cor:scaling}). The identity also expresses the density at the origin of the superdiffusive limit through the \emph{diffusive} walk with parameter $1-a$, and gives a numerical scheme for $f_a(0)$ that converges much faster than the local limit theorem (\cref{sec:numerics}).

\paragraph{2. The moment threshold.} For $r<a$ the moments are governed by the limit law, and a logarithm appears at the threshold $r=a$ (\cref{thm:moments}):
\[
\E[\tau_N^r]\sim\E[|W|^{-r/a}]\,N^{r/a}\quad(r<a),\qquad\E[\tau_N^a]\sim2(2a-1)f_a(0)\,N\log N .
\]
The logarithm comes from the whole window $N^{1/a}\ll n\ll N^2$. For $r>a$, $\E[\tau_N^r]\sim f_a(0)J_{a,r}N^{2r+1-2a}$ with $J_{a,r}:=\int_0^\infty rt^{r-1}\Gamma_a(t)\,dt$.

\paragraph{3. The intermediate window.} We prove $\PP(\tau_N>n)\asymp Nn^{-a}$ uniformly for $N^{1/a}\le n\le N^2$, and $\PP(\tau_N>n)\sim2f_a(0)Nn^{-a}$ inside it (\cref{thm:tail,prop:window}). The lower bound is new; it relies on an explicit discrete sub-solution of the killed Kolmogorov recursion (\cref{lem:barrier}), a method independent of that of~\cite{Qin26}.

\paragraph{4. The critical regime.} At $p=3/4$ we obtain two-sided tail bounds on the window $N^2/\log N\lesssim n\lesssim N^2$ and the moments of order $r\le1/2$: $\E[\tau_N^r]\sim\E[|G|^{-2r}]b_N^r$ for $r<1/2$ and $\E[\tau_N^{1/2}]\sim\frac1{2\sqrt\pi}N\log\log N/\sqrt{\log N}$ (\cref{thm:critical}). The main tool is the critical local limit theorem of Murahara and Tokumitsu~\cite{MT26}, which replaces the local estimate of~\cite{FHM21} (see \cref{rem:FHM}). We also determine the limit profile, $\sqrt{\log N}\,\PP(\tau_N>tN^2)\to\Gamma_{1/2}(t)/(2\sqrt\pi)$, and hence $\E[\tau_N^r]\sim\frac{J_{1/2,r}}{2\sqrt\pi}\frac{N^{2r}}{\sqrt{\log N}}$ for $r>1/2$; in particular
\[
\E[\tau_N]\sim\kappa\,\frac{N^2}{\sqrt{\log N}},\qquad\kappa:=\frac{J_{1/2}}{2\sqrt\pi}\approx1.023\ \ \text{(numerically)}
\]
(\cref{thm:critconst}). This gives the constant in the order $N^2/\sqrt{\log N}$ of the mean obtained by Qin~\cite[Prop.~3.1(i)]{Qin26}, where the change of measure is not available.

\paragraph{5. A restart method at a macroscopic time.} This is the main methodological novelty of the paper. We restart the walk at time $\eps N^2$, where its law is locally flat on the scale $N$, follow it by the diffusion $dX_s=\frac asX_sds+dB_s$ (\cref{lem:invariance}), reverse time under Lebesgue measure (\cref{lem:duality}), and show that the paths that leave the interval before time $\eps N^2$ and return to it carry negligible mass (\cref{prop:returned}). This gives the limit profile for every $1/2\le a<1$ (\cref{thm:profile}). For $a>1/2$ it is a second proof of \cref{cor:scaling} which uses the local limit theorem of~\cite{TV26} but not the change of measure; combined with Qin's formula it gives \cref{thm:identity} again. At $a=1/2$, where the change of measure degenerates, it gives \cref{thm:critconst}. The method thus treats the critical and the superdiffusive regimes in a unified way, and it uses only local limit theorems, an invariance principle, a time-reversal identity and elementary martingale and coupling estimates.

\subsection{Notation}\label{sec:notation}
We collect here the notation used in the statements and in \cref{tab:overview,tab:moments}.

\smallskip\noindent\emph{Parameters.} $a:=2p-1$ and $\delta:=2a-1$. When the parameter of the walk must be specified, $\PP^{(b)}$ and $\E^{(b)}$ refer to the ERW with parameter $b$ (memory parameter $(1+b)/2$) and symmetric first step; in particular $\E^{(1-a)}$ refers to the diffusive walk with parameter $1-a\in(0,1/2)$. The walk is diffusive for $a<1/2$, critical for $a=1/2$ and superdiffusive for $1/2<a<1$. We write $\Lambda_n:=\{k\in\Z:|k|\le n,\ k\equiv n\ (\mathrm{mod}\ 2)\}$, so that $S_n\in\Lambda_n$.

\smallskip\noindent\emph{Limit laws.} $T$ is the exit time of a standard Brownian motion from $(-1,1)$. For $a<1/2$, $T_p$ is the exit time from $(-1,1)$ of the noise reinforced Brownian motion, the centred Gaussian process with covariance $(1-2a)^{-1}t^as^{1-a}$ for $s\le t$, and $\theta_p:=\E[T_p]$. At $a=1/2$, $G$ is a standard Gaussian variable and $b_N\sim N^2/(2\log N)$ is the normalisation of~\cite{RM26}. For $1/2<a<1$, $W$ is the almost sure limit of $S_n/n^a$, $f_{q,a}$ its density and $f_a(0)=f_{q,a}(0)$ the value at the origin, which does not depend on $q$.

\smallskip\noindent\emph{The limit profile.} For $1/2\le a<1$, $t>0$ and $x\in(-1,1)$, let $B$ be a standard Brownian motion and
\begin{equation}\label{eq:h}
h_a(t,x):=\PP\Bigl(\sup_{0<s\le t}\Bigl|\Bigl(\frac st\Bigr)^ax-s^a\!\int_s^tu^{-a}\,dB_u\Bigr|<1\Bigr),
\end{equation}
and
\[
\Gamma_a(t):=t^{-a}\int_{-1}^1h_a(t,x)\,dx .
\]
The process inside the probability solves $dX_s=\frac asX_s\,ds+dB_s$ on $(0,t]$ with $X_t=x$; its variance $s^{2a}\int_s^tu^{-2a}du$ tends to $0$ as $s\to0$. Thus $h_a(t,x)$ is the probability that this diffusion, conditioned to end at $x$ at time $t$, has stayed in $(-1,1)$. Note that $\Gamma_a(t)\le2t^{-a}$ and $\Gamma_a(t)\sim2t^{-a}$ as $t\to0$. For $r>a$ set
\[
J_{a,r}:=\int_0^\infty rt^{r-1}\Gamma_a(t)\,dt,\qquad J_a:=J_{a,1},\qquad\kappa:=\frac{J_{1/2}}{2\sqrt\pi} .
\]
Numerically $\kappa\approx1.023$ (\cref{sec:numerics}). $C_{\rm exit}$ is the constant in Qin's asymptotics $\E[\tau_N]\sim C_{\rm exit}N^{3-2a}$~\cite[Prop.~3.1]{Qin26}; by \cref{cor:scaling}, $C_{\rm exit}=f_a(0)J_a$.

\smallskip\noindent\emph{Asymptotic notation.} $x_N\sim y_N$ means $x_N/y_N\to1$; $x_N=o(y_N)$ means $x_N/y_N\to0$; $x_N=O(y_N)$ and $x_N\lesssim y_N$ mean $|x_N|\le Cy_N$, resp.\ $x_N\le Cy_N$, for a constant $C$ that does not depend on $N$; $x_N\asymp y_N$ means that $x_N/y_N$ stays in a compact subset of $(0,\infty)$. Inside a formula, $\Theta(y_N)$ stands for a quantity $x_N$ with $x_N\asymp y_N$; for instance $e^{-\Theta(t/N^2)}$ lies between $e^{-c_1t/N^2}$ and $e^{-c_2t/N^2}$ for constants $0<c_1\le c_2$. $\cvlaw$ denotes convergence in law, for random variables as well as for processes (in the Skorokhod space).

\smallskip
\Cref{tab:overview} summarises the state of knowledge on $\E[\tau_N]$, and \cref{tab:moments} on all moments. In the critical and superdiffusive regimes the mean is not given by the limit law, since $\E[|G|^{-2}]=\E[|W|^{-1/a}]=\infty$. The exponent $3-2a$ tends to $2$ as $a\downarrow1/2$ (\cref{rem:crossover}).

\begin{table}[tp]
\centering\small
\renewcommand{\arraystretch}{1.35}
\begin{tabularx}{\textwidth}{@{}>{\raggedright\arraybackslash}p{2.1cm}>{\raggedright\arraybackslash}p{3.3cm}>{\raggedright\arraybackslash}p{3.0cm}L@{}}
\toprule
Regime & Typical size of $\tau_N$ & $\E[\tau_N]$ & Source\\
\midrule
$p<\tfrac34$, $p\ne\tfrac12$ ($a<\tfrac12$) & $\tau_N/N^2\cvlaw T_p$ & $\sim\theta_pN^2$ & \cite{AZ26}; law also~\cite{RM26}\\
$p=\tfrac12$ & $\tau_N/N^2\cvlaw T$ & $=N^2$ & classical\\
$p=\tfrac34$ ($a=\tfrac12$) & $\tau_N/b_N\cvlaw |G|^{-2}$, $b_N\sim\frac{N^2}{2\log N}$ & $\sim\kappa N^2/\sqrt{\log N}$, $\kappa\approx1.023$ & law~\cite{RM26}; order~\cite{Qin26}; constant: \cref{thm:critconst}\\
$\tfrac34<p<1$ ($\tfrac12<a<1$) & $\tau_N/N^{1/a}\to|W|^{-1/a}$ a.s. & $\sim C_{\rm exit}N^{3-2a}$, $C_{\rm exit}=f_a(0)J_a$ & law~\cite{RM26}; mean~\cite{Qin26}; constant: \cref{cor:scaling}\\
$p=1$ & $\tau_N=N$ & $=N$ & trivial\\
\bottomrule
\end{tabularx}
\caption{The mean escape time of the ERW from $(-N,N)$. Notation as in \cref{sec:notation}.}
\label{tab:overview}

\bigskip

\centering\small
\renewcommand{\arraystretch}{1.35}
\begin{tabularx}{\textwidth}{@{}>{\raggedright\arraybackslash}p{1.6cm}>{\raggedright\arraybackslash}p{1.3cm}>{\raggedright\arraybackslash}p{3.9cm}L@{}}
\toprule
Regime & Order $r$ & $\E[\tau_N^r]$ & Source\\
\midrule
$a<\tfrac12$ & all $r>0$ & $\sim\E[T_p^r]\,N^{2r}$ & \cref{prop:diffusive};~\cite{AZ26,RM26}\\
\midrule
\multirow{3}{*}{$a=\tfrac12$} & $r<\tfrac12$ & $\sim\E[|G|^{-2r}]\,b_N^r$ & \cref{thm:critical}; law~\cite{RM26}\\
& $r=\tfrac12$ & $\sim\frac1{2\sqrt\pi}\,\frac{N\log\log N}{\sqrt{\log N}}$ & \cref{thm:critical}\\
& $r>\tfrac12$ & $\sim\frac{J_{1/2,r}}{2\sqrt\pi}\,\frac{N^{2r}}{\sqrt{\log N}}$ & \cref{thm:critconst}; order for $r=1$:~\cite{Qin26}\\
\midrule
\multirow{3}{*}{$\tfrac12<a<1$} & $r<a$ & $\sim\E[|W|^{-r/a}]\,N^{r/a}$ & \cref{thm:moments}; law~\cite{RM26}\\
& $r=a$ & $\sim2(2a-1)f_a(0)\,N\log N$ & \cref{thm:moments}\\
& $r>a$ & $\sim f_a(0)J_{a,r}\,N^{2r+1-2a}$ & \cref{thm:moments}; $r=1$:~\cite{Qin26}\\
\bottomrule
\end{tabularx}
\caption{All positive moments of the escape time. Notation as in \cref{sec:notation}.}
\label{tab:moments}
\end{table}

\subsection{Main results}

\begin{restatable}[Density at the origin and Qin's constant]{theorem}{resIdentity}\label{thm:identity}
Let $1/2<a<1$ and let $c_a$ be the constant of~\cite[Prop.~3.7]{Qin26} (recalled in \cref{sec:identity}). Then
\[
f_a(0)=c_a\sqrt{\frac{2a-1}{2\pi}} .
\]
Equivalently, $f_a(0)=\sqrt{\delta/(2\pi)}\;\E^{(1-a)}[\mathcal Z_\infty]$, where $\mathcal Z_\infty$ is the almost sure limit of an explicit functional of the ERW with parameter $1-a$.
\end{restatable}

\begin{restatable}[Limit profile in the superdiffusive regime]{corollary}{resScaling}\label{cor:scaling}
Let $1/2<a<1$. For every $t>0$ and every $q$, the limit $\mathcal H_a(t)=\lim_{N}N^{2a-1}\PP(\tau_N>tN^2)$ of~\cite[Prop.~3.8]{Qin26} is
\[
\mathcal H_a(t)=f_a(0)\,\Gamma_a(t).
\]
In particular $J_{a,r}<\infty$ for $r>a$, and the constant of~\cite[Prop.~3.1]{Qin26} is $C_{\rm exit}=f_a(0)J_a$.
\end{restatable}
The convergence $N^{2a-1}\PP(\tau_N>tN^2)\to f_a(0)\Gamma_a(t)$ is also proved in \cref{sec:restart} (\cref{thm:profile}) without using~\cite{Qin26}. Hence \cref{thm:moments}(iii), and in particular the value $C_{\rm exit}=f_a(0)J_a$, do not depend on Qin's change of measure; this change of measure is needed only for \cref{thm:identity}.

\begin{restatable}[Lower bound on the whole window]{theorem}{resTail}\label{thm:tail}
Let $1/2<a<1$. There are $c>0$ and $N_0$ such that, for all $N\ge N_0$ and $n\ge N^{1/a}+1$,
\[
\PP(\tau_N>n)\ge cNn^{-a}e^{-13n/N^2}.
\]
\end{restatable}
Together with the upper bounds
\[
\PP(\tau_N>n)\le CNn^{-a},\qquad\PP(\tau_N>n)\le CN^{1-2a}2^{-n/(2N^2)}\quad(n\ge N^2),
\]
which are essentially contained in~\cite{Qin26} and recalled in \cref{prop:upper}, this gives $\PP(\tau_N>n)\asymp Nn^{-a}$ on the whole window $N^{1/a}\le n\le N^2$. The resulting shape of the tail, and its comparison with the diffusive regime~\cite{AZ26,CGP26}, are discussed in \cref{sec:tailshape}.

\begin{restatable}[Sharp asymptotics in the window]{proposition}{resWindow}\label{prop:window}
Let $1/2<a<1$ and $\omega_N\to\infty$. Then
\[
\sup_{\omega_NN^{1/a}\le n\le N^2/(\omega_N\log N)}\ \Bigl|\frac{\PP(\tau_N>n)}{2f_a(0)\,N\,n^{-a}}-1\Bigr|\xrightarrow[N\to\infty]{}0 .
\]
\end{restatable}

\begin{restatable}[Moments, superdiffusive regime]{theorem}{resMoments}\label{thm:moments}
Let $1/2<a<1$.
\begin{enumerate}[label=\textup{(\roman*)}]
\item For $0<r<a$: $\E[\tau_N^r]\sim\E[|W|^{-r/a}]\,N^{r/a}$, and $\E[|W|^{-r/a}]<\infty$.
\item For $r=a$: $\E[\tau_N^a]\sim2(2a-1)f_a(0)\,N\log N$.
\item For $r>a$: $\E[\tau_N^r]\sim f_a(0)J_{a,r}\,N^{2r+1-2a}$.
\end{enumerate}
\end{restatable}
In part (iii) the order $N^{2r+1-2a}$ follows from \cref{thm:tail,prop:upper}, and for $r=1$ it is Qin's theorem~\cite[Prop.~3.1]{Qin26}; the new point is the constant. As $r\downarrow a$, $J_{a,r}\to\infty$ because $\Gamma_a(t)\sim2t^{-a}$, consistently with the logarithm in (ii).

\begin{restatable}[Critical regime]{theorem}{resCritical}\label{thm:critical}
Let $a=1/2$. There are $0<c\le C<\infty$, $\delta_0>0$ and $N_0$ such that for $N\ge N_0$:
\begin{enumerate}[label=\textup{(\roman*)}]
\item for $n\ge\delta_0N^2/\log N$, $\PP(\tau_N>n)\ge cN(n\log N)^{-1/2}e^{-Cn/N^2}$;
\item $\E[\tau_N^r]\sim\E[|G|^{-2r}]b_N^r$ for $0<r<1/2$, and
\[
\E[\tau_N^{1/2}]\sim\frac1{2\sqrt\pi}\,\frac{N\log\log N}{\sqrt{\log N}} .
\]
\end{enumerate}
\end{restatable}
The constant in (ii) comes from the sharp asymptotics
\[
\PP(\tau_N>n)\sim\frac N{\sqrt{\pi n\log N}},\qquad\frac{N^2}{\log N}\ll n\ll\frac{N^2}{\log\log N},
\]
on the critical window (\cref{prop:critwindow}), the analogue of \cref{prop:window}; it is consistent with $J_{1/2,r}\to\infty$ as $r\downarrow1/2$ in \cref{thm:critconst}. Part (i), combined with the upper bound $\PP(\tau_N>n)\le CN/\sqrt{n\log N}$, which is essentially in~\cite{Qin26} and recalled in \cref{prop:critupper}, gives two-sided bounds on the whole window $N^2/\log N\lesssim n\lesssim N^2$. It also gives $\E[\tau_N^r]\asymp N^{2r}/\sqrt{\log N}$ for $r>1/2$, the case $r=1$ being~\cite[Prop.~3.1(i)]{Qin26}.

\begin{restatable}[Critical constant]{theorem}{resCritConst}\label{thm:critconst}
Let $a=1/2$. For every $t>0$,
\[
\lim_{N\to\infty}\sqrt{\log N}\,\PP(\tau_N>tN^2)=\frac{\Gamma_{1/2}(t)}{2\sqrt\pi},
\]
and for every $r>1/2$, $\E[\tau_N^r]\sim\frac{J_{1/2,r}}{2\sqrt\pi}\,\frac{N^{2r}}{\sqrt{\log N}}$, with $J_{1/2,r}<\infty$. In particular
\[
\E[\tau_N]\sim\kappa\,\frac{N^2}{\sqrt{\log N}},\qquad\kappa=\frac{J_{1/2}}{2\sqrt\pi}.
\]
\end{restatable}
Numerically $\kappa\approx1.023$ (\cref{sec:numerics}); this value is not part of the theorem. The factor $1/(2\sqrt\pi)$ comes from the local density $(2\pi n\log n)^{-1/2}$ at $n=\eps N^2$, given by~\cref{K:MT}. The proof is the restart argument of \cref{sec:restart}, which also gives a second proof of \cref{cor:scaling} (\cref{thm:profile}).

\subsection{Outline}\label{sec:outline}
\Cref{sec:prelim} presents the preliminaries and the results from the literature that we use. \Cref{sec:identity} proves \cref{thm:identity,cor:scaling}. \Cref{sec:superdiff} proves \cref{thm:tail,prop:window,thm:moments}: upper bounds, a lower bound through an explicit sub-solution of the killed recursion, and the asymptotics in the window and of the moments. \Cref{sec:restart} develops the restart method (invariance principle, duality and control of the returned mass) and proves the limit profile for $1/2\le a<1$; \cref{sec:critical} treats the critical regime, including \cref{thm:critical,thm:critconst}, and, more briefly, the diffusive one. \Cref{sec:numerics} reports exact numerical computations. \Cref{sec:discussion} discusses the shape of the tail and lists some open questions.

\section{Preliminaries}\label{sec:prelim}

\paragraph{Markov structure.} Among $X_1,\dots,X_n$ there are $(n+S_n)/2$ steps $+1$, so
\begin{equation}\label{eq:transition}
\PP(X_{n+1}=1\mid\mathcal F_n)=\tfrac12\Bigl(1+\frac{aS_n}{n}\Bigr),\qquad n\ge1,
\end{equation}
with $\mathcal F_n=\sigma(X_1,\dots,X_n)$. Thus $(S_n)_{n\ge1}$ is a time-inhomogeneous Markov chain. Put $p^+_n(y):=\frac12(1+ay/n)$, $p^-_n(y):=\frac12(1-ay/n)$; they lie in $[0,1]$ for $|y|\le n$. We write $\PP_{m,z}$ for the law of $(S_k)_{k\ge m}$ started at time $m$ from $z\in\Lambda_m$, and, under $\PP_{m,z}$, $\tau_N:=\inf\{k\ge m:|S_k|\ge N\}$. When several parameters appear, we write $\PP^{(b)}$ and $\E^{(b)}$ for the law of the ERW with parameter $b=2p-1\in(-1,1)$, i.e.\ with memory parameter $p=(1+b)/2$, and with symmetric first step ($q=1/2$) unless stated otherwise.

\begin{lemma}[Reflection]\label{lem:symmetry}
Since $p^+_n(-y)=p^-_n(y)$, the map $z\mapsto-z$ preserves the transitions; hence the law of $(|S_n|)_{n\ge1}$, and of $\tau_N$, does not depend on $q$.
\end{lemma}
\begin{proof}
$|S_1|=1$ whatever $q$, and from time $1$ on the chains started at $1$ and at $-1$ are mirror images.
\end{proof}

\paragraph{Martingale.} Let $A_1:=1$ and $A_m:=\prod_{j=1}^{m-1}(1+a/j)$. Then $M_m:=S_m/A_m$ is a martingale under every $\PP_{k,z}$, $m\ge k$, with
\begin{equation}\label{eq:incr}
|M_{m+1}-M_m|=\frac{|X_{m+1}-aS_m/m|}{A_{m+1}}\le\frac{1+a}{A_{m+1}}\qquad(|S_m|\le m).
\end{equation}
For $0<a<1$, $A_m/m^a$ is nondecreasing (Bernoulli's inequality) with limit $1/\Gamma(1+a)$, hence
\begin{equation}\label{eq:Abounds}
m^a\le A_m\le m^a/\Gamma(1+a),\qquad m\ge1 .
\end{equation}

\paragraph{Results from the literature.} To keep the paper self-contained and to ease reading, we state here the known results that we use, in the form in which we use them, with precise references.

\begin{theorem}[Bercu~{\cite[Thm.~3.7]{Ber18}}; see also~\cite{BB16,CGS17b}]\label{K:as}
If $1/2<a<1$, then $S_n/n^a\to W$ almost surely, where $W$ is non-degenerate.
\end{theorem}

\begin{theorem}[Guérin, Laulin and Raschel~{\cite[Thm.~1.3]{GLR26}}]\label{K:density}
If $1/2<a<1$, then $W$ has a positive, bounded, smooth density $f_{q,a}$.
\end{theorem}
Since the chains started at time $1$ from $1$ and from $-1$ are mirror images (proof of \cref{lem:symmetry}), $f_{q,a}(x)=qf_a(x)+(1-q)f_a(-x)$ with $f_a:=f_{1,a}$. In particular $f_{q,a}(0)=f_a(0)$, and $f_\ast:=\min_{|y|\le1}f_{q,a}(y)>0$.

\begin{theorem}[Trinas and Valle~{\cite[Thm.~3.1]{TV26}}]\label{K:LLT}
If $1/2<a<1$, then, uniformly in $q\in[0,1]$,
\[
\lim_{n\to\infty}\sup_{k\in\Lambda_n}\Bigl|\frac{n^a}{2}\PP(S_n=k)-f_{q,a}(k/n^a)\Bigr|=0.
\]
\end{theorem}

\begin{theorem}[Murahara and Tokumitsu~{\cite[Thm.~1.1]{MT26}}]\label{K:MT}
Let $0\le p\le3/4$, and write $\mu_n$ and $\sigma_n^2$ for the mean and the variance of $S_n$ under $\PP_q$. Then
\[
\lim_{n\to\infty}\sup_{q\in[0,1]}\sup_{s\in\Lambda_n}\Bigl|\frac{\sigma_n}{2}\PP_q(S_n=s)-\varphi\Bigl(\frac{s-\mu_n}{\sigma_n}\Bigr)\Bigr|=0,
\]
where $\varphi$ is the standard Gaussian density. At $p=3/4$, $\sigma_n^2\sim n\log n$.
\end{theorem}

\begin{theorem}[Ramírez-González and Machado~{\cite[Lemma~5.5, Prop.~5.4]{RM26}}]\label{K:RM}
If $1/2<a<1$, then $\tau_N/N^{1/a}\to|W|^{-1/a}$ almost surely. If $a=1/2$, then $\tau_N/b_N\cvlaw|G|^{-2}$, with $b_N\sim N^2/(2\log N)$ and $G\sim\mathcal N(0,1)$.
\end{theorem}
For $a>1/2$ the first statement follows directly from \cref{K:as,K:density}: on the event where $S_m/m^a\to W\ne0$, one has, for $m$ large,
\[
(|W|-\eps)\,m^a\le|S_m|\le(|W|+\eps)\,m^a .
\]

\begin{theorem}[André and Zuaznábar~{\cite[Thm.~1, Prop.~1]{AZ26}}]\label{K:AZ}
For every $p<1$ there are $C_3,C_4>0$ with $\PP(\tau_N>t)\le C_3e^{-C_4t/N^2}$ for all $N$ and $t$. For $p<3/4$, $\tau_N/N^2\cvlaw T_p$.
\end{theorem}

Qin's change of measure~\cite[Props.~3.7, 3.8]{Qin26} is recalled in \cref{sec:identity}, where it is used.

\paragraph{Killed recursion.} Fix $N$. For $n\ge1$ and $z\in\Z$ let $u_n(z):=\PP(S_n=z)$ and $v_n(z):=\PP(\tau_N>n,\ S_n=z)$, and define the operator
\[
(T_ng)(z):=g(z-1)\,p^+_n(z-1)+g(z+1)\,p^-_n(z+1)
\]
on functions on $\Z$. Then $u_{n+1}=T_nu_n$ and $v_{n+1}=T^{(N)}_nv_n$, where $T^{(N)}_ng:=\1_{\{|z|<N\}}T_ng$. These are deterministic functions on $\Z$, and inequalities between them, such as $g\le v$, hold for every $z\in\Z$.

\begin{lemma}[Comparison]\label{lem:comparison}
Let $m\ge N$ and let $(g_n)_{n\ge m}$ be supported in $\{|y|<N\}$ with $g_{n+1}\le T^{(N)}_ng_n$ for $n\ge m$ and $g_m\le v_m$. Then $g_n\le v_n$ for all $n\ge m$.
\end{lemma}
\begin{proof}
$v_{n+1}-g_{n+1}\ge T^{(N)}_n(v_n-g_n)\ge0$ by induction, since $p^+_n(y),p^-_n(y)\ge0$ for $|y|\le N\le n$.
\end{proof}

\section{The density of the limit at the origin}\label{sec:identity}

\paragraph{Qin's change of measure~\cite[Sect.~3]{Qin26}.} Let $1/2<a<1$, let $\bar a:=1-a$, which lies in $(0,1/2)$, and recall $\delta=2a-1$. Thus $\PP^{(a)}$ is the law of our superdiffusive walk and $\PP^{(\bar a)}$ that of the diffusive ERW with parameter $\bar a$, i.e.\ with memory parameter $1-a/2$, both with symmetric first step (\cref{sec:prelim}). Under $\PP^{(\bar a)}$ define, for $n\ge1$,
\[
\mathcal D_n:=\prod_{k=1}^{n-1}\frac{1+a\vartheta_k}{1+\bar a\vartheta_k},\qquad \vartheta_k:=\frac{X_{k+1}S_k}{k},\qquad \mathcal Z_n:=n^{\delta/2}\,\mathcal D_n\,\exp\Bigl(-\frac{\delta S_n^2}{2n}\Bigr).
\]
Qin~\cite[Prop.~3.7]{Qin26} proves that $\mathcal Z_n\to\mathcal Z_\infty\in(0,\infty)$ almost surely and in $L^1(\PP^{(\bar a)})$, and sets $c_a:=\E^{(\bar a)}[\mathcal Z_\infty]\in(0,\infty)$. With $G_t:=t^{1-a}B_{t^\delta}/\sqrt\delta$, he proves~\cite[Prop.~3.8]{Qin26}
\begin{equation}\label{eq:Qin}
\lim_{m\to\infty}m^\delta\,\PP^{(a)}\bigl(\tau_m>\lfloor m^2t\rfloor\bigr)=\mathcal H_a(t):=c_a\,t^{-\delta/2}\,\E\Bigl[e^{\delta G_t^2/(2t)}\,\1_{\{\sup_{0\le s\le t}|G_s|<1\}}\Bigr],
\end{equation}
and $\E^{(a)}[\tau_m]\sim C_{\rm exit}m^{2-\delta}$ with $C_{\rm exit}=\int_0^\infty\mathcal H_a(t)\,dt$.

\begin{lemma}[Exact change of measure]\label{lem:com}
For every $n\ge1$ and every bounded $g:\{-1,1\}^n\to\R$, $\E^{(\bar a)}[\mathcal D_n\,g(X_1,\dots,X_n)]=\E^{(a)}[g(X_1,\dots,X_n)]$.
\end{lemma}
\begin{proof}
By~\eqref{eq:transition}, for $\beta\in\{a,\bar a\}$ and $x\in\{-1,1\}^n$ with partial sums $s_k$,
$\PP^{(\beta)}(X_1=x_1,\dots,X_n=x_n)=\frac12\prod_{k=1}^{n-1}\frac12\bigl(1+\beta x_{k+1}s_k/k\bigr)$,
and the factors with $\beta=\bar a$ are positive because $|x_{k+1}s_k/k|\le1$ and $\bar a<1$. The ratio of the two probabilities is $\mathcal D_n$ evaluated at $x$.
\end{proof}

\begin{lemma}[Local averages at the diffusive scale]\label{lem:localavg}
Let $1/2<a<1$, $q\in[0,1]$, and let $g:\R\to\R$ be continuous with $|g(y)|\le C(1+|y|)^{-2}$. Then
\[
\lim_{n\to\infty}n^{a-1/2}\,\E_q\bigl[g(S_n/\sqrt n)\bigr]=f_a(0)\int_\R g(y)\,dy .
\]
\end{lemma}
\begin{proof}
By \cref{K:LLT}, $\PP_q(S_n=k)=\frac{2}{n^a}\bigl(f_{q,a}(k/n^a)+\eps_n(k)\bigr)$ for $k\in\Lambda_n$, with $\sup_k|\eps_n(k)|\to0$. Hence
\[
n^{a-1/2}\E_q[g(S_n/\sqrt n)]=\frac{2}{\sqrt n}\sum_{k\in\Lambda_n}\bigl(f_{q,a}(k/n^a)+\eps_n(k)\bigr)\,g(k/\sqrt n).
\]
The points $k/\sqrt n$, $k\in\Lambda_n$, have spacing $2/\sqrt n$. Hence the sums $\frac2{\sqrt n}\sum_{k\in\Lambda_n}|g(k/\sqrt n)|$ are bounded, and $\frac2{\sqrt n}\sum_{k\in\Lambda_n}g(k/\sqrt n)\to\int g$ (the part of the integral over $|y|>\sqrt n$ is controlled by the decay of $g$). The term with $\eps_n$ is therefore $o(1)$. Fix $R>0$. For $|k|\le R\sqrt n$, $|k/n^a|\le Rn^{1/2-a}\to0$, so $f_{q,a}(k/n^a)=f_{q,a}(0)+o(1)$ uniformly there, by continuity. For $|k|>R\sqrt n$, the contribution of $f_{q,a}(k/n^a)-f_{q,a}(0)$ is at most $2\|f_{q,a}\|_\infty\frac2{\sqrt n}\sum_{|k|>R\sqrt n}|g(k/\sqrt n)|\le C'/R$. Letting $n\to\infty$ and then $R\to\infty$, and using $f_{q,a}(0)=f_a(0)$, gives the claim.
\end{proof}

\resIdentity*

\begin{proof}
By \cref{lem:com} with $g=n^{\delta/2}e^{-\delta S_n^2/(2n)}$,
\[
\E^{(\bar a)}[\mathcal Z_n]=n^{\delta/2}\,\E^{(a)}\Bigl[\exp\Bigl(-\frac{\delta S_n^2}{2n}\Bigr)\Bigr].
\]
As $n\to\infty$ the left-hand side tends to $c_a$, by the $L^1$ convergence in~\cite[Prop.~3.7]{Qin26}. Since $\delta/2=a-1/2$, \cref{lem:localavg} with $g(y)=e^{-\delta y^2/2}$ shows that the right-hand side tends to $f_a(0)\int e^{-\delta y^2/2}dy=f_a(0)\sqrt{2\pi/\delta}$.
\end{proof}

\begin{remark}
The proof shows more generally that
\[
n^{a-1/2}\,\E^{(a)}[g(S_n/\sqrt n)]\to f_a(0)\int g ,
\]
i.e.\ at the diffusive scale $\sqrt n\ll n^a$ the superdiffusive walk looks locally like Lebesgue measure with intensity $f_a(0)$. Through \cref{lem:com}, this is the same statement as the convergence
\[
\E^{(\bar a)}\bigl[\mathcal Z_ne^{\delta S_n^2/(2n)}g(S_n/\sqrt n)\bigr]\to c_a\E\bigl[e^{\delta G_1^2/2}g(G_1)\bigr]=c_a\sqrt{\delta/2\pi}\int g,
\] which follows, for compactly supported $g$, from two facts established by Qin: $\mathcal Z_n\to\mathcal Z_\infty$ in $L^1(\PP^{(\bar a)})$~\cite[Prop.~3.7]{Qin26}, and the joint convergence $\bigl((S_{\lfloor ns\rfloor}/\sqrt n)_{s\ge0},\mathcal Z_\infty\bigr)\cvlaw\bigl((G_s)_{s\ge0},\mathcal Z_\infty\bigr)$ under $\PP^{(\bar a)}$, with $G$ independent of $\mathcal Z_\infty$~\cite[(39), proof of Prop.~3.8]{Qin26}, which Qin derives from the stable functional central limit theorem of Tokumitsu~\cite[Thm.~1.3]{Tok26}. The identity is the consistency condition between the two descriptions. Numerically, $c_a$ is far easier to compute than $f_a(0)$ through \cref{K:LLT}, because the Gaussian average removes the slowly decaying local corrections (\cref{sec:numerics}).
\end{remark}

\begin{lemma}[Gaussian bridge]\label{lem:bridge}
For $t>0$,
\[
\E\bigl[e^{\delta G_t^2/(2t)}\1_{\{\sup_{s\le t}|G_s|<1\}}\bigr]=\sqrt{\delta/(2\pi t)}\int_{-1}^1h_a(t,x)\,dx .
\]
Consequently $\mathcal H_a(t)=c_a\sqrt{\delta/(2\pi)}\,\Gamma_a(t)$.
\end{lemma}
\begin{proof}
$G$ is a continuous centred Gaussian process with $G_0=0$ and, for $s\le r$, $\operatorname{Cov}(G_s,G_r)=s^{1-a}r^{1-a}s^{\delta}/\delta=s^ar^{1-a}/\delta$; in particular $G_t\sim\mathcal N(0,t/\delta)$. Conditionally on $G_t=x$, $(G_s)_{s\le t}$ is Gaussian with mean $\frac{\operatorname{Cov}(G_s,G_t)}{\operatorname{Var}G_t}x=(s/t)^ax$ and covariance, for $s\le r\le t$,
\[
\frac{s^ar^{1-a}}{\delta}-\frac{s^at^{1-a}\,r^at^{1-a}}{\delta\,t}=\frac{s^ar^a}{\delta}\bigl(r^{1-2a}-t^{1-2a}\bigr).
\]
The process $X_s=(s/t)^ax-s^a\int_s^tu^{-a}dB_u$ of~\eqref{eq:h} has the same mean and the same covariance, since $s^ar^a\int_r^tu^{-2a}du$ equals the right-hand side above; it has continuous paths on $(0,t]$ tending to $0$ at $0$. Hence, for almost every $x$,
\[
\PP\Bigl(\sup_{s\le t}|G_s|<1\Bigm| G_t=x\Bigr)=h_a(t,x),
\]
and
\[
\E\bigl[e^{\delta G_t^2/(2t)}\1_{\{\sup|G|<1\}}\bigr]=\int_{-1}^1\sqrt{\tfrac{\delta}{2\pi t}}\,e^{-\delta x^2/(2t)}e^{\delta x^2/(2t)}h_a(t,x)\,dx .
\]
Multiplying by $c_at^{-\delta/2}$ and using $t^{-\delta/2}t^{-1/2}=t^{-a}$ gives the second claim.
\end{proof}

\resScaling*

\begin{proof}
By \cref{lem:bridge,thm:identity}, $\mathcal H_a=f_a(0)\Gamma_a$, and~\eqref{eq:Qin} gives the limit for the symmetric first step; by \cref{lem:symmetry} it holds for every $q$. Replacing $\lfloor tN^2\rfloor$ by $tN^2$ is harmless since $\PP(\tau_N>s)$ is monotone in $s$ and the limit is continuous in $t$. Finally $J_a=C_{\rm exit}/f_a(0)<\infty$, and $J_{a,r}<\infty$ for $r>a$ follows from $\Gamma_a(t)\le2t^{-a}$ near $0$ and the bound $f_a(0)\Gamma_a(t)\le C2^{-t/2}$ for $t\ge1$, which is the limit of \cref{prop:upper}(ii).
\end{proof}

\begin{remark}[The profile as a PDE solution]
Formally $h_a$ solves
\[
\partial_th=\tfrac12\partial_x^2h-\tfrac at\,x\,\partial_xh\quad\text{on }(0,\infty)\times(-1,1),\qquad h(0^+,\cdot)=1,\quad h(t,\pm1)=0.
\] We use this only to compute $\Gamma_a$ and $J_a$ numerically (\cref{sec:numerics}).
\end{remark}

\begin{remark}[Heuristic behind \cref{cor:scaling}]
Since $S_n/n^a\to W$ almost surely (\cref{K:as}), survival up to time $tN^2$ requires, roughly, $|W|(tN^2)^a\lesssim N$, that is $|W|\lesssim t^{-a}N^{1-2a}$. On this small scale the density of $W$ is close to $f_a(0)$, which explains the factor $f_a(0)N^{1-2a}$. Given such a value of $W$, the walk is governed by its fluctuations $S_n-Wn^a$, which are Gaussian of order $\sqrt n$~\cite[Thm.~2.3]{KT19}. They are also asymptotically independent of $W$, even at the level of processes. Tokumitsu~\cite[Thm.~1.1]{Tok26} proves a functional central limit theorem for the increments of the walk after time $n$, jointly with the limit $W$, in which the limiting Brownian motion is independent of $W$ (mixing convergence); at a fixed time this also follows from the stable form of Heyde's central limit theorem for martingale tail sums~\cite[Thm.~3.2 and proof of Cor.~3.5]{HH80}. The profile $\Gamma_a(t)$ is the probability that these fluctuations keep the walk in $(-N,N)$ up to time $tN^2$, integrated against a flat law for $W$; this is the Lebesgue representation made explicit in \cref{sec:restart}. Using the independence on events of the form $\{|W|\le yN^{1-2a}\}$, with $y>0$ fixed, whose probability tends to $0$ as $N\to\infty$, and for the whole path is heuristic; \cref{cor:scaling} makes it rigorous.
\end{remark}

\section{Tail bounds and moments in the superdiffusive regime}\label{sec:superdiff}

This section proves \cref{thm:tail,prop:window,thm:moments}. \Cref{sec:upper} gives the upper bounds (\cref{prop:upper}), \cref{sec:lower} the lower bound on the whole window through an explicit sub-solution of the killed recursion, and \cref{sec:proofs} combines them.

\subsection{Upper bounds}\label{sec:upper}

The two lemmas of this subsection are equivalent to~\cite[Lemmas~3.4 and~3.2]{Qin26}; we give short proofs because the contraction identity in the first reappears in \cref{sec:lower}.

\begin{lemma}[Uniform local bound]\label{lem:sup}
Let $0<a<1$ and $\pi_n:=\prod_{j=1}^{n-1}(1-a/j)$. There are constants $C_a,C_a'>0$, depending only on $a$, such that for all $n\ge1$
\[
\sup_z\PP(S_n=z)\le C_a\pi_n\le C_a'n^{-a}.
\]
\end{lemma}
\begin{proof}
Let $\mu_n:=\sup_zu_n(z)$ and $n_a:=\lceil2a/(1-a)\rceil$. For $n\ge n_a$ and $z\in\Lambda_{n+1}$ with $|z|\le n-1$, the coefficients are nonnegative and
$p^+_n(z-1)+p^-_n(z+1)=1-a/n$, so $u_{n+1}(z)\le(1-a/n)\mu_n$. For $z=\pm(n+1)$, $u_{n+1}(z)\le\frac{1+a}2\mu_n\le(1-a/n)\mu_n$ since $n\ge2a/(1-a)$. Hence $\mu_n\le\pi_n/\pi_{n_a}$ for all $n$ (trivially for $n<n_a$), which is the first inequality with $C_a:=1/\pi_{n_a}$. Finally $\pi_1=1$ and, for $n\ge2$, by Gautschi's inequality,
\[
\pi_n=\frac{\Gamma(n-a)}{\Gamma(1-a)\Gamma(n)}\le\frac{(n-1)^{-a}}{\Gamma(1-a)}\le\frac{2^an^{-a}}{\Gamma(1-a)},
\]
which gives the second inequality with $C_a':=C_a\max\{1,2^a/\Gamma(1-a)\}$.
\end{proof}
The identity $p^+_n(z-1)+p^-_n(z+1)=1-a/n$ is the discrete form of the fact that the drift field $ax/t$ has divergence $a/t$.

\begin{lemma}[Restart from any state]\label{lem:restart}
Let $0\le a<1$, $m\ge1$ and $z\in\Lambda_m$ with $|z|<N$. Then $\PP_{m,z}(\tau_N>m+2N^2)\le1/2$. Moreover, for all $n,j\ge0$,
\[
\PP(\tau_N>n+2jN^2)\le2^{-j}\,\PP(\tau_N>n).
\]
\end{lemma}
\begin{proof}
Under $\PP_{m,z}$, $R_k:=|S_k|$ moves up with probability $\frac12(1+aR_k/k)\ge\frac12$ when $R_k>0$, and to $1$ from $0$. Coupling $R_{m+k}$ with $|\sigma_k|$, $\sigma$ a simple random walk from $|z|$, through common uniform variables preserves $R_{m+k}\ge|\sigma_k|$ (equal states: up-probabilities ordered; distinct states: the parity gap is at least $2$). So $\tau_N-m$ is at most the exit time of $\sigma$, whose mean is at most $N^2$; conclude by Markov's inequality and the Markov property.
\end{proof}

\begin{proposition}[Upper bounds]\label{prop:upper}
Let $1/2<a<1$. There is $C<\infty$ such that:
\begin{enumerate}[label=\textup{(\roman*)}]
\item for all $N,n\ge1$, $\PP(\tau_N>n)\le\min\{1,\ CNn^{-a}\}$;
\item for all $N\ge1$ and $n\ge N^2$, $\PP(\tau_N>n)\le CN^{1-2a}2^{-n/(2N^2)}$.
\end{enumerate}
\end{proposition}
These bounds are essentially contained in~\cite{Qin26} (Lemmas~3.2 and~3.4 and the proof of Prop.~3.5); we include the short proof for completeness.
\begin{proof}
$\PP(\tau_N>n)\le\PP(|S_n|<N)\le N\sup_zu_n(z)\le CNn^{-a}$. For $n\ge N^2$, with $j=\lfloor(n-N^2)/(2N^2)\rfloor$, \cref{lem:restart} and (i) give
\[
\PP(\tau_N>n)\le2^{-j}CN^{1-2a}\le2^{3/2}CN^{1-2a}2^{-n/(2N^2)}.
\]
\end{proof}

\subsection{Lower bounds: a barrier for the killed recursion}\label{sec:lower}

\begin{lemma}[Discrete sub-solution]\label{lem:barrier}
Let $0<a<1$, let $K\ge5$ be an integer, let $\chi(x):=(1-x^2)^2$ on $[-1,1]$, and let
\[
w_n(z):=n^{-a}e^{-3n/K^2}\chi(z/K)\,\1_{\{|z|\le K,\ z\in\Lambda_n\}}.
\]
Then $w_{n+1}(z)\le(T_nw_n)(z)$ for every $z\in\Z$ and every $n\ge\max(3K,10)$.
\end{lemma}
\begin{proof}
Fix $n\ge\max(3K,10)$. We have $w_{n+1}(z)=0\le T_nw_n(z)$ when $z\notin\Lambda_{n+1}$ or $|z|\ge K$, since $w_n\ge0$, and $p^+_n,p^-_n\ge0$ on $|y|\le K+1\le n$. Let $z\in\Lambda_{n+1}$, $|z|\le K-1$, $h:=1/K$, $x:=z/K$. Since $\chi(\pm1)=0$, the identity $w_n(z\pm1)=n^{-a}e^{-3n/K^2}\chi(x\pm h)$ also holds when $|z\pm1|=K$. We must show $F\ge R$, where
\[
F:=\chi(x-h)p^+_n(z-1)+\chi(x+h)p^-_n(z+1),\qquad R:=(1+1/n)^{-a}e^{-3h^2}\chi(x).
\]
Write $\Sigma:=\chi(x+h)+\chi(x-h)$ and $\Delta:=\chi(x+h)-\chi(x-h)$. Then
\[
F=\tfrac12\bigl(1-\tfrac an\bigr)\Sigma-\tfrac{az}{2n}\Delta .
\]
As $\chi$ is a quartic with $\chi'=4x^3-4x$, $\chi''=12x^2-4$, $\chi'''=24x$ and $\chi''''=24$, Taylor's formula is exact:
\[
\Sigma=2\chi+h^2(12x^2-4)+2h^4,\qquad\Delta=8hx(x^2-1)+8h^3x .
\]
Using $zh=x$,
\[
F=\Bigl(1-\frac an\Bigr)\bigl[\chi+h^2(6x^2-2)+h^4\bigr]+\frac{4a}{n}x^2(1-x^2)-\frac{4a}{n}h^2x^2 .
\]
Let $\alpha:=a/n$ and $y:=3h^2\le1$. The bounds $(1+1/n)^{-a}\le1-\alpha+\frac{a(a+1)}{2n^2}$ (alternating series) and $e^{-y}\le1-y+\frac{y^2}2$ give
\[
R\le\Bigl[(1-\alpha)(1-y)+\frac{y^2}2+\frac2{n^2}\Bigr]\chi .
\] Since $3\chi+6x^2-2=1+3x^4\ge1$ and $0\le\chi\le1$,
\[
F-R\ge(1-\alpha)h^2(1+3x^4)-4\alpha h^2-\frac{9h^4}2-\frac2{n^2}\ge h^2\Bigl(1-\frac{5a}n\Bigr)-\frac{9h^4}2-\frac2{n^2}\ge0,
\]
because $1-5a/n\ge\frac12$ ($n\ge10$), $\frac92h^4\le\frac14h^2$ ($K\ge5$) and $\frac2{n^2}\le\frac2{9K^2}\le\frac14h^2$ ($n\ge3K$).
\end{proof}

\begin{remark}
The diffusive part contributes $h^2(6x^2-2)$, negative near the centre, and the damping $e^{-3n/K^2}$ contributes $3h^2\chi$; their sum is $h^2(1+3x^4)>0$. The outward drift contributes $\frac{4a}nx^2(1-x^2)\ge0$, and the rate $a/n$ at which it spreads mass is exactly compensated by the factor $n^{-a}$.
\end{remark}

\begin{lemma}[Initial lower bound]\label{lem:initial}
Let $1/2<a<1$, $n_1:=\lceil N^{1/a}\rceil$, $K:=\lfloor N/2\rfloor$. For $N$ large, $v_{n_1}(z)\ge f_\ast n_1^{-a}$ for all $z\in\Lambda_{n_1}$ with $|z|\le K$.
\end{lemma}
\begin{proof}
$v_{n_1}(z)=u_{n_1}(z)-\PP(\tau_N\le n_1,S_{n_1}=z)$. Since $|z|\le K\le n_1^a$, \cref{K:LLT} gives $u_{n_1}(z)\ge\frac2{n_1^a}(f_\ast-o(1))\ge\frac32f_\ast n_1^{-a}$. By the strong Markov property at $\tau_N$ and \cref{lem:symmetry}, the second term is at most $\sup_{N\le k\le n_1}\PP_{k,N}(S_{n_1}\le K)$. Under $\PP_{k,N}$,
\[
\{S_{n_1}\le K\}\subset\{M_{n_1}-M_k\le-N/(2A_k)\}
\]
because $A_{n_1}\ge A_k$ and $K\le N/2$. Using~\eqref{eq:incr}, \eqref{eq:Abounds}, the bound $\sum_{m\ge k}A_{m+1}^{-2}\le k^{1-2a}/(2a-1)$ and the Azuma--Hoeffding inequality, we get
\[
\PP_{k,N}(S_{n_1}\le K)\le\exp\Bigl(-\frac{N^2\Gamma(1+a)^2}{4k^{2a}}\cdot\frac{2a-1}{2(1+a)^2k^{1-2a}}\Bigr)=e^{-c_\ast N^2/k},
\]
$c_\ast:=\Gamma(1+a)^2(2a-1)/(8(1+a)^2)$; this is at most $e^{-c_\ast N^2/n_1}$. As $n_1\le2N^{1/a}$ and $1/a<2$, this is at most $\frac12f_\ast n_1^{-a}$ for $N$ large.
\end{proof}

\resTail*

\begin{proof}
For $N$ large, $K\ge5$ and $n_1\ge\max(3K,10,N)$. Let $g_n:=f_\ast e^{3n_1/K^2}w_n$, $n\ge n_1$. Then $g_{n_1}\le v_{n_1}$ by \cref{lem:initial}, and $g_{n+1}\le T_ng_n=T^{(N)}_ng_n$ since $g_n$ vanishes for $|z|\ge K$. By \cref{lem:comparison}, $v_n\ge g_n$, so
\[
\PP(\tau_N>n)\ge f_\ast n^{-a}e^{-3(n-n_1)/K^2}\sum_{z\in\Lambda_n,|z|\le K}\chi(z/K).
\] At least $K/4$ points of $\Lambda_n$ lie in $[-K/2,K/2]$, where $\chi\ge9/16$, so the sum is at least $\frac9{64}K\ge\frac3{64}N$; and $3/K^2\le13/N^2$ for $N\ge51$.
\end{proof}

\subsection{Proofs of the window asymptotics and of the moments}\label{sec:proofs}

We use $\E[X^r]=\int_0^\infty rt^{r-1}\PP(X>t)\,dt$ and $\PP(\tau_N>t)=\PP(\tau_N>\lfloor t\rfloor)$.

\resWindow*

\begin{proof}
\emph{Upper bound.} By \cref{K:LLT},
\[
u_n(z)=\frac2{n^a}\bigl(f_{q,a}(z/n^a)+\eps_n(z)\bigr)\qquad\text{with }\sup|\eps_n|\to0 .
\]
In the window, $|z|<N$ implies $|z|/n^a\le\omega_N^{-a}\to0$, and $\Lambda_n\cap(-N,N)$ has $N+O(1)$ points. Hence
\[
\PP(\tau_N>n)\le\PP(|S_n|<N)=2f_a(0)Nn^{-a}(1+o(1)).
\]

\emph{Lower bound.} For $\eta\in(0,1/2)$,
\[
\PP(\tau_N>n)\ge\PP\bigl(|S_n|<(1-\eta)N\bigr)-\PP\bigl(\tau_N\le n,\ |S_n|<(1-\eta)N\bigr).
\]
The first term is $2(1-\eta)f_a(0)Nn^{-a}(1+o(1))$. For the second, the argument of \cref{lem:initial}, with $N/A_k-(1-\eta)N/A_n\ge\eta N/A_k$, gives the bound
\[
e^{-4c_\ast\eta^2N^2/n}\le N^{-4c_\ast\eta^2\omega_N}=o(N^{1-2a})=o(Nn^{-a}).
\]
Let $\eta\downarrow0$.
\end{proof}

\resMoments*

\begin{proof}
\emph{(i)} By \cref{K:RM}, $\tau_N/N^{1/a}\to|W|^{-1/a}$ a.s. For $r'\in(r,a)$, \cref{prop:upper} with $t_0=N^{1/a}$ give
\begin{align*}
\E[\tau_N^{r'}]&\le t_0^{r'}+CNr'\int_{t_0}^{N^2}t^{r'-1-a}\,dt+CN^{1-2a}\int_{N^2}^\infty r't^{r'-1}2^{-t/(2N^2)}\,dt\\
&\le C'\bigl(N^{r'/a}+N^{2r'+1-2a}\bigr)\le C''N^{r'/a},
\end{align*}
since $2r'+1-2a-r'/a=(2a-1)(r'-a)/a<0$. So $(\tau_N/N^{1/a})^r$ is uniformly integrable, and $\E[|W|^{-r/a}]<\infty$ (also directly, since $f_{q,a}$ is bounded and $r/a<1$).

\emph{(ii)} Let $\omega_N:=\log N$, $t_1:=\omega_NN^{1/a}$, $t_2:=N^2/(\omega_N\log N)$. The integral over $[0,t_1]$ is at most $t_1^a=o(N\log N)$. By \cref{prop:window}, that over $[t_1,t_2]$ equals $(1+o(1))2f_a(0)N\int_{t_1}^{t_2}at^{-1}dt=(1+o(1))2(2a-1)f_a(0)N\log N$, since $\log(t_2/t_1)=(2-1/a)\log N-O(\log\log N)$. By \cref{prop:upper}(i), the integral over $[t_2,N^2]$ is $O(N\log\log N)$, and by \cref{prop:upper}(ii) that over $[N^2,\infty)$ is $O(N)$.

\emph{(iii)} Write $\E[\tau_N^r]=N^{2r}\int_0^\infty rt^{r-1}\PP(\tau_N>tN^2)\,dt$. By \cref{prop:upper}, for all $N$,
\[
N^{2a-1}\PP(\tau_N>tN^2)\le D(t):=Ct^{-a}\1_{t\le1}+C2^{-t/2}\1_{t>1},
\]
and $rt^{r-1}D(t)$ is integrable because $r>a$. By \cref{cor:scaling} (or \cref{thm:profile}, which does not use~\cite{Qin26}) and dominated convergence,
\[
N^{2a-1-2r}\,\E[\tau_N^r]\to f_a(0)\int_0^\infty rt^{r-1}\Gamma_a(t)\,dt=f_a(0)J_{a,r}.
\] (Without \cref{cor:scaling}, the same bounds together with \cref{thm:tail} give $\E[\tau_N^r]\asymp N^{2r+1-2a}$.)
\end{proof}

\section{Restarting at a macroscopic time}\label{sec:restart}

This section develops the restart method, which gives the scaling limit in the critical and superdiffusive regimes alike, without the change of measure. The idea is to restart the walk at time $m=\eps N^2$, where its law is locally flat on the scale $N$, to follow it afterwards by a diffusion, to convert the result into the profile $\Gamma_a$ by a time-reversal identity, and to show that the paths that left the interval before time $m$ and are back inside at time $m$ carry negligible mass.

Throughout, $0<a<1$, $0<\eps<t$ and $m=m_N:=\lfloor\eps N^2\rfloor$. Let $B$ be a standard Brownian motion. For $x,y\in\R$ define the \emph{forward} process started at time $\eps$ from $x$ and the \emph{backward} process ending at time $t$ at $y$ (the process of~\eqref{eq:h}):
\begin{align*}
X^{\eps,x}_s&:=\Bigl(\frac s\eps\Bigr)^ax+s^a\!\int_\eps^su^{-a}\,dB_u, && s\ge\eps,\\
\widehat X^{t,y}_s&:=\Bigl(\frac st\Bigr)^ay-s^a\!\int_s^tu^{-a}\,dB_u, && 0<s\le t.
\end{align*}
The first solves $dX_s=\frac asX_s\,ds+dB_s$, $X_\eps=x$. For $|x|,|y|<1$ put
\[
\Psi^a_\eps(t,x):=\PP\Bigl(\sup_{\eps\le s\le t}|X^{\eps,x}_s|<1\Bigr),\qquad h^\eps_a(t,y):=\PP\Bigl(\sup_{\eps\le s\le t}|\widehat X^{t,y}_s|<1\Bigr),
\]
and set both to $0$ for $|x|\ge1$, resp.\ $|y|\ge1$. As $\eps\downarrow0$ the events defining $h^\eps_a$ decrease to $\{|\widehat X^{t,y}_s|<1\ \forall s\in(0,t]\}$, which equals $\{\sup_{0<s\le t}|\widehat X^{t,y}_s|<1\}$ because $\widehat X^{t,y}_s\to0$ almost surely as $s\to0$; hence $h^\eps_a(t,y)\downarrow h_a(t,y)$. The almost sure convergence holds for every $0<a<1$. The first term of $\widehat X^{t,y}_s$ is deterministic and tends to $0$. For the second, $r\mapsto\int_{t-r}^tu^{-a}\,dB_u=\int_0^r(t-v)^{-a}\,d\widetilde B_v$, with $\widetilde B_v:=B_t-B_{t-v}$ a Brownian motion, is a continuous martingale on $[0,t)$ with quadratic variation $V(t-r)$, where $V(s):=\int_s^tu^{-2a}\,du$. By the Dambis--Dubins--Schwarz theorem, $\int_s^tu^{-a}\,dB_u=\beta_{V(s)}$ for a Brownian motion $\beta$. If $V(s)\to\infty$ (that is, $a\ge1/2$), the law of the iterated logarithm gives $s^a|\beta_{V(s)}|\le2s^a\sqrt{V(s)\log\log V(s)}$ for $s$ small, and $s^{2a}V(s)\log\log V(s)\to0$, since $V(s)\le s^{1-2a}/(2a-1)$ for $a>1/2$ and $V(s)=\log(t/s)$ for $a=1/2$. If $a<1/2$, $V$ is bounded and $s^a\beta_{V(s)}\to0$ trivially.

\begin{lemma}[Invariance principle from a macroscopic state]\label{lem:invariance}
Let $T>\eps$, $x\in(-1,1)$ and $z_N\in\Lambda_m$ with $z_N/N\to x$. Under $\PP_{m,z_N}$, the process $(S_{\lfloor sN^2\rfloor}/N)_{\eps\le s\le T}$ converges in law in the Skorokhod space $D[\eps,T]$ to $(X^{\eps,x}_s)_{\eps\le s\le T}$. Moreover $x\mapsto\Psi^a_\eps(t,x)$ is continuous on $(-1,1)$, and for $t\in(\eps,T]$ and $\eta\in(0,1)$,
\[
\lim_{N\to\infty}\ \sup_{z\in\Lambda_m,\ |z|\le(1-\eta)N}\bigl|\PP_{m,z}(\tau_N>tN^2)-\Psi^a_\eps(t,z/N)\bigr|=0 .
\]
\end{lemma}
\begin{proof}
Let $\kappa_a:=1/\Gamma(1+a)$, so that $A_n=\kappa_an^a(1+o(1))$ by~\eqref{eq:Abounds}. Under $\PP_{m,z}$, $M_n=S_n/A_n$ ($n\ge m$) is a martingale with increments $\xi_{n+1}/A_{n+1}$, where $\xi_{n+1}:=X_{n+1}-aS_n/n$, $|\xi_{n+1}|\le2$ and $\E[\xi_{n+1}^2\mid\mathcal F_n]=1-a^2S_n^2/n^2$. Consequently $\E_{m,z}[M_n^2]\le z^2/A_m^2+4\sum_{k>m}^{n}A_k^{-2}$, which gives $\E_{m,z}[S_n^2]\le C(\eps,T)N^2$ for $|z|\le N$ and $m\le n\le TN^2$. Put
\[
Y^N_s:=\kappa_aN^{2a-1}\bigl(M_{\lfloor sN^2\rfloor}-M_m\bigr),\qquad \eps\le s\le T .
\]
Its jumps are at most $2\kappa_aN^{2a-1}/A_m\to0$, and its predictable quadratic variation is
\[
\langle Y^N\rangle_s=\kappa_a^2N^{4a-2}\sum_{k=m}^{\lfloor sN^2\rfloor-1}\frac{1-a^2S_k^2/k^2}{A_{k+1}^2}.
\]
The deterministic part converges to $\int_\eps^su^{-2a}du$, uniformly in $s$, and the expectation of the remaining part is at most $CN^{4a-2}\sum_{k\ge m}N^2k^{-2-2a}=O(N^{-2})$. By the martingale functional central limit theorem (e.g.~\cite[Thm.~7.1.4]{EK86}), $Y^N\cvlaw\int_\eps^\cdot u^{-a}dB_u$. Since $\kappa_aN^{2a-1}M_m=\kappa_aN^{2a-1}z_N/A_m\to\eps^{-a}x$ and $A_{\lfloor sN^2\rfloor}/(\kappa_aN^{2a})\to s^a$ uniformly on $[\eps,T]$,
\[
\frac{S_{\lfloor sN^2\rfloor}}N=\frac{A_{\lfloor sN^2\rfloor}}{\kappa_aN^{2a}}\bigl(\kappa_aN^{2a-1}M_m+Y^N_s\bigr)\Longrightarrow s^a\Bigl(\eps^{-a}x+\int_\eps^su^{-a}dB_u\Bigr)=X^{\eps,x}_s .
\]
Under $\PP_{m,z}$ with $|z|<N$, $\{\tau_N>tN^2\}=\{\sup_{\eps\le s\le t}|S_{\lfloor sN^2\rfloor}|/N<1\}$ (up to the rounding of $tN^2$, which is immaterial by monotonicity in $t$ and continuity of the limit). The functional $\omega\mapsto\sup_{[\eps,t]}|\omega|$ is continuous at continuous paths. Its law under the limit has no atom at $1$: $Z_s:=s^{-a}X^{\eps,x}_s$ is a Brownian motion run with the deterministic clock $\rho(s)=\int_\eps^su^{-2a}du$, and $|X_s|<1$ means $|Z_s|<s^{-a}$; a Brownian motion that touches a $C^1$ curve crosses it immediately, almost surely, and $\PP(|X_t|=1)=0$. This gives the pointwise convergence $\PP_{m,z_N}(\tau_N>tN^2)\to\Psi^a_\eps(t,x)$. Continuity of $\Psi^a_\eps(t,\cdot)$ follows from $X^{\eps,x}=X^{\eps,0}+(\cdot/\eps)^ax$ and the same absence of an atom, and uniform convergence on $|x|\le1-\eta$ follows from pointwise convergence along every sequence $z_N/N\to x$ by the usual compactness argument.
\end{proof}

\begin{lemma}[Duality]\label{lem:duality}
For $0<\eps<t$ and measurable $\phi,\psi:\R\to[0,\infty)$,
\begin{multline*}
\eps^{-a}\!\int_\R\phi(x)\,\E\Bigl[\1_{\{\sup_{[\eps,t]}|X^{\eps,x}|<1\}}\psi(X^{\eps,x}_t)\Bigr]dx\\
=t^{-a}\!\int_\R\psi(y)\,\E\Bigl[\1_{\{\sup_{[\eps,t]}|\widehat X^{t,y}|<1\}}\phi(\widehat X^{t,y}_\eps)\Bigr]dy .
\end{multline*}
In particular:
\begin{enumerate}[label=\textup{(\roman*)}]
\item $\eps^{-a}\int_{-1}^1\Psi^a_\eps(t,x)\,dx=t^{-a}\int_{-1}^1h^\eps_a(t,y)\,dy$, which decreases to $\Gamma_a(t)$ as $\eps\downarrow0$;
\item $\Gamma_a(t)=\eps^{-a}\int_{-1}^1\Psi^a_\eps(t,x)\,h_a(\eps,x)\,dx$;
\item $\Gamma_a(t)\le2\,(0.683)^{\lfloor t\rfloor-1}$ for $t\ge2$; hence $J_{a,r}<\infty$ for every $r>a$.
\end{enumerate}
\end{lemma}
\begin{proof}
Let $\rho(s):=\int_\eps^su^{-2a}du$, $R:=\rho(t)$, and $g(r):=s^{-a}$ where $\rho(s)=r$. The process $Z_s:=s^{-a}X^{\eps,x}_s=\eps^{-a}x+\int_\eps^su^{-a}dB_u$ is $\beta_{\rho(s)}$ for a Brownian motion $\beta$ started at $\xi:=\eps^{-a}x$, and $\widehat Z_s:=s^{-a}\widehat X^{t,y}_s=t^{-a}y-\int_s^tu^{-a}dB_u$ is $\widehat\beta_{R-\rho(s)}$ for a Brownian motion $\widehat\beta$ started at $\eta:=t^{-a}y$. The constraint $|X_s|<1$ reads $|\beta_r|<g(r)$, and $|\widehat X_s|<1$ reads $|\widehat\beta_{r}|<g(R-r)$. Changing variables $x=\eps^a\xi$ and $y=t^a\eta$, the two sides become
\begin{gather*}
\int d\xi\ \E_\xi\bigl[\1_{\{|\beta_r|<g(r)\,\forall r\le R\}}\,\phi(\eps^a\beta_0)\,\psi(t^a\beta_R)\bigr]\quad\text{and}\\
\int d\eta\ \E_\eta\bigl[\1_{\{|\widehat\beta_r|<g(R-r)\,\forall r\le R\}}\,\psi(t^a\widehat\beta_0)\,\phi(\eps^a\widehat\beta_R)\bigr].
\end{gather*}
They are equal because Brownian motion started from Lebesgue measure is reversible: under $\int d\xi\,\PP_\xi$, the path $(\beta_{R-r})_{0\le r\le R}$ has the same law as $(\beta_r)_{0\le r\le R}$, by the symmetry of the heat kernel on finite-dimensional cylinders.

(i) is the case $\phi=\psi=\1_{(-1,1)}$, together with $h^\eps_a\downarrow h_a$ and dominated convergence. For (ii), take $\phi=h_a(\eps,\cdot)$ and $\psi=\1_{(-1,1)}$. For $s\le\eps$, $\widehat X^{t,y}_s=(s/\eps)^a\widehat X^{t,y}_\eps-s^a\int_s^\eps u^{-a}dB_u$, where the integral is independent of $(\widehat X^{t,y}_r)_{\eps\le r\le t}$, which depends only on the increments of $B$ on $[\eps,t]$. So, given $(\widehat X^{t,y}_r)_{r\ge\eps}$, the path on $(0,\eps]$ is the backward process ending at time $\eps$ at $\widehat X^{t,y}_\eps$, and $h_a(t,y)=\E[\1_{\{\sup_{[\eps,t]}|\widehat X^{t,y}|<1\}}h_a(\eps,\widehat X^{t,y}_\eps)]$. Integrate in $y$. For (iii), apply (ii) with $\eps=1$: $\Gamma_a(t)\le2\sup_x\Psi^a_1(t,x)$. For $k\ge1$, given $X_k$, $X_{k+1}$ is Gaussian with variance $(k+1)^{2a}\int_k^{k+1}u^{-2a}du\ge1$, so by Anderson's inequality it lies in $(-1,1)$ with probability at most $\PP(|\mathcal N(0,1)|<1)<0.683$; apply the Markov property at the integer times in $[1,t]$. Finiteness of $J_{a,r}$ follows from this and $\Gamma_a(t)\le2t^{-a}$.
\end{proof}

\begin{theorem}[Upper bound for the scaling limit]\label{thm:upperprofile}
Let $1/2\le a<1$ and $t>0$. Then
\[
\begin{aligned}
&\limsup_{N\to\infty}N^{2a-1}\PP(\tau_N>tN^2)\le f_a(0)\,\Gamma_a(t)&&\text{if }1/2<a<1,\\
&\limsup_{N\to\infty}\sqrt{\log N}\,\PP(\tau_N>tN^2)\le\frac{\Gamma_{1/2}(t)}{2\sqrt\pi}&&\text{if }a=1/2.
\end{aligned}
\]
\end{theorem}
\begin{proof}
Fix $\eps\in(0,t)$. By the Markov property at time $m$, dropping the constraint before $m$,
\begin{equation}\label{eq:U}
\PP(\tau_N>tN^2)\le U_\eps(N):=\sum_{z\in\Lambda_m,\ |z|<N}\PP(S_m=z)\,\PP_{m,z}(\tau_N>tN^2).
\end{equation}
By \cref{lem:invariance}, and since at most $\eta N+2$ points $z$ of $\Lambda_m$ satisfy $(1-\eta)N<|z|<N$, letting $\eta\downarrow0$ we obtain
\begin{equation}\label{eq:Riemann}
\sum_{z\in\Lambda_m,\ |z|<N}\PP_{m,z}(\tau_N>tN^2)=\frac N2\Bigl(\int_{-1}^1\Psi^a_\eps(t,x)\,dx+o(1)\Bigr).
\end{equation}
If $a>1/2$, \cref{K:LLT} gives $\PP(S_m=z)=\frac2{m^a}(f_{q,a}(z/m^a)+o(1))$ uniformly, and $|z|/m^a\le N/m^a\to0$; hence $\PP(S_m=z)=\frac2{m^a}(f_a(0)+o(1))$ uniformly on $|z|<N$, and
\[
N^{2a-1}U_\eps(N)\to f_a(0)\,\eps^{-a}\int_{-1}^1\Psi^a_\eps(t,x)\,dx .
\]
If $a=1/2$, \cref{K:MT} gives $\PP(S_m=z)\le\frac2{\sigma_m}((2\pi)^{-1/2}+o(1))$ with $\sigma_m=N\sqrt{2\eps\log N}\,(1+o(1))$, so
\[
\limsup_{N\to\infty}\sqrt{\log N}\,U_\eps(N)\le\frac{\eps^{-1/2}}{2\sqrt\pi}\int_{-1}^1\Psi^{1/2}_\eps(t,x)\,dx .
\]
In both cases \cref{lem:duality}(i) turns the bound into
\[
f_a(0)\,t^{-a}\!\int_{-1}^1h^\eps_a(t,y)\,dy,\qquad\text{respectively}\qquad\frac{t^{-1/2}}{2\sqrt\pi}\int_{-1}^1h^\eps_{1/2}(t,y)\,dy,
\]
and these decrease to $f_a(0)\Gamma_a(t)$, respectively $\Gamma_{1/2}(t)/(2\sqrt\pi)$, as $\eps\downarrow0$.
\end{proof}

For $a>1/2$ this is the upper half of \cref{cor:scaling}, obtained from \cref{K:LLT} alone, without the change of measure; it does not use \cref{thm:identity}. The lower half requires controlling the \emph{returned mass}
\begin{align*}
\mathcal R_\eps(N)&:=U_\eps(N)-\PP(\tau_N>tN^2)\\
&=\sum_{z\in\Lambda_m,\ |z|<N}\PP(\tau_N\le m,\ S_m=z)\,\PP_{m,z}(\tau_N>tN^2),
\end{align*}
the contribution of paths that left $(-N,N)$ before time $m$ and are back inside at time $m$. Note that $\PP(\tau_N\le m)\to1$, since the walk has spread far beyond $N$ at time $m$; the point is that very few of these paths are back near the origin.

\paragraph{Control of the returned mass.} Throughout, $1/2\le a<1$, and $C,c$ denote positive constants depending only on $a$ (and on $t$ when indicated). Recall~\eqref{eq:incr} and~\eqref{eq:Abounds}.

\begin{lemma}[Survival from near the boundary]\label{lem:nearboundary}
For $m<n$ and $z\in\Lambda_m$ with $|z|<N$, $\PP_{m,z}(\tau_N>n)\le C_0\,(N-|z|)/\sqrt{n-m}$, with an absolute constant $C_0$.
\end{lemma}
\begin{proof}
By the coupling in the proof of \cref{lem:restart} (valid for $a\ge0$ and from any initial time), $|S_{m+j}|\ge|\sigma_j|$ for a simple random walk $\sigma$ with $\sigma_0=|z|$. On $\{\tau_N>n\}$, $|\sigma_j|\le|S_{m+j}|<N$ for $j\le n-m$, so $\sigma$ does not reach $N$ before time $n-m$. With $d:=N-|z|\ge1$ and the reflection principle, this has probability $\PP_0(\max_{j\le n-m}\sigma_j<d)\le\PP_0(|\sigma_{n-m}|\le d)\le(2d+1)\,C/\sqrt{n-m}$.
\end{proof}

\begin{lemma}[Leaving the boundary against the drift]\label{lem:drift}
Let $N\le k<m$. Then
\[
\PP_{k,N}(S_m<N)\le
\begin{cases}
\exp\bigl(-c\,N^2(m-k)/m^2\bigr), & m/2\le k<m,\\[2pt]
\exp\bigl(-c\,N^2/(k\,\ell_a(m/k))\bigr), & N\le k<m/2,
\end{cases}
\]
where $\ell_a(x):=\log x$ if $a=1/2$ and $\ell_a(x):=1$ if $a>1/2$.
\end{lemma}
The condition $k\ge N$ only says that $(k,N)$ is an admissible state; it is the range of the exit time, since $\tau_N\ge N$. If $m/2\le N$ the second case is empty; below, $m=\lfloor\eps N^2\rfloor$ with $\eps$ fixed and $N\to\infty$, so both cases occur.
\begin{proof}
Under $\PP_{k,N}$, $\{S_m<N\}=\{M_m-M_k<-\lambda\}$ with
\[
\lambda:=\frac N{A_k}-\frac N{A_m}=\frac N{A_m}\Bigl(\frac{A_m}{A_k}-1\Bigr).
\]
By the Azuma--Hoeffding inequality and~\eqref{eq:incr}, the probability is at most $\exp(-\lambda^2/(2(1+a)^2V))$, where
\[
V:=\sum_{j=k+1}^{m}A_j^{-2}\le\sum_{j=k+1}^mj^{-2a}.
\]
Also
\[
\frac{A_m}{A_k}-1=\prod_{j=k}^{m-1}\Bigl(1+\frac aj\Bigr)-1\ge a\sum_{j=k}^{m-1}\frac1j\ge a\log\frac mk .
\]

If $k\ge m/2$: $A_m/A_k-1\ge a(m-k)/m$ and $1/A_m\ge\Gamma(1+a)m^{-a}$, so $\lambda\ge a\Gamma(1+a)N(m-k)m^{-1-a}$, while $V\le(m-k)k^{-2a}\le4(m-k)m^{-2a}$. Hence $\lambda^2/(2(1+a)^2V)\ge cN^2(m-k)/m^2$.

If $k<m/2$: $A_k/A_m\le1/(1+a\log2)$, so
\[
\lambda=(N/A_k)(1-A_k/A_m)\ge cN/A_k\ge cNk^{-a},
\]
while $V\le\log(m/k)$ for $a=1/2$ and $V\le k^{1-2a}/(2a-1)$ for $a>1/2$. Hence the exponent is at least $cN^2/(k\,\ell_a(m/k))$.
\end{proof}

\begin{lemma}[Depth of a return]\label{lem:depth}
For $N\le k<m$,
\[
\E_{k,N}\bigl[(N-|S_m|)\1_{\{|S_m|<N\}}\bigr]\le\sqrt{m-k}\;\PP_{k,N}(S_m<N)^{1/2}.
\]
\end{lemma}
\begin{proof}
With the same coupling started at $(k,N)$, $|S_m|\ge|\sigma_{m-k}|$ with $\sigma_0=N$. On $\{|S_m|<N\}$, $0<N-|S_m|\le N-|\sigma_{m-k}|\le|N-\sigma_{m-k}|$. By the Cauchy--Schwarz inequality the expectation is at most
\[
\E\bigl[(\sigma_{m-k}-N)^2\bigr]^{1/2}\,\PP_{k,N}(|S_m|<N)^{1/2}=\sqrt{m-k}\;\PP_{k,N}(|S_m|<N)^{1/2},
\]
and $\{|S_m|<N\}\subset\{S_m<N\}$.
\end{proof}

Let $L_N:=N^{2a-1}$ if $a>1/2$ and $L_N:=\sqrt{\log N}$ if $a=1/2$.

\begin{proposition}[Returned mass]\label{prop:returned}
Let $1/2\le a<1$ and $t>0$. There are $C_t<\infty$ and $c>0$ such that for every $\eps\in(0,\min\{t/2,1\}]$,
\[
\limsup_{N\to\infty}L_N\,\mathcal R_\eps(N)\le C_t\bigl(\eps^{1-a}+\eps^{-a}e^{-c/\eps}\bigr).
\]
\end{proposition}
\begin{proof}
All statements below are for $N\ge N_0(\eps)$, which is all that the $\limsup$ requires. Write $n:=\lfloor tN^2\rfloor$.

\emph{Decomposition.} Exits happen exactly at $\pm N$. By the strong Markov property at $\tau_N$ and \cref{lem:symmetry} (note $\PP_{m,z}(\tau_N>n)=\PP_{m,-z}(\tau_N>n)$),
\[
\mathcal R_\eps(N)=\sum_{k=N}^{m-1}p_k\,w_k,\qquad p_k:=\PP(\tau_N=k),
\]
with $w_k:=\E_{k,N}\bigl[\1_{\{|S_m|<N\}}\PP_{m,S_m}(\tau_N>n)\bigr]$,
where the walk is not killed between $k$ and $m$, which only enlarges $w_k$. Since $n-m\ge tN^2/3$, \cref{lem:nearboundary,lem:depth} give
\begin{equation}\label{eq:w}
w_k\le\min\Bigl\{\PP_{k,N}(S_m<N),\ C_t\sqrt{u_k}\;\PP_{k,N}(S_m<N)^{1/2}\Bigr\},\qquad u_k:=\frac{m-k}{N^2}.
\end{equation}

\emph{Tail bounds.} Let $F_k:=\PP(\tau_N>k)$, so that $p_k=F_{k-1}-F_k$. By \cref{prop:upper}(i) for $a>1/2$, and by \cref{prop:critupper} for $a=1/2$ (whose proof uses only \cref{K:MT,lem:restart}),
\begin{equation}\label{eq:F}
L_NF_k\le C\,(N^2/k)^a\qquad\text{for }k\ge k_0,
\end{equation}
with $k_0:=N$ if $a>1/2$ and $k_0:=\lceil4N^2/\log N\rceil$ if $a=1/2$. For $N$ large, $N\le k_0<m/2$.

\emph{Summation by parts.} If $w_k\le W_k$ on $\{k_1,\dots,k_2\}$, then
\begin{equation}\label{eq:abel}
\begin{aligned}
\sum_{k=k_1}^{k_2}p_kw_k&\le F_{k_1-1}W_{k_1}+\sum_{k=k_1}^{k_2-1}F_k\,(W_{k+1}-W_k)\\
&\le F_{k_1-1}W_{k_1}+\Bigl(\sup_{k_1\le k<k_2}F_k\Bigr)\operatorname{TV}(W).
\end{aligned}
\end{equation}

\emph{Exits in $[m/2,m)$.} Since $m\le\eps N^2$, \cref{lem:drift} gives the bound $\PP_{k,N}(S_m<N)\le e^{-cu_k/\eps^2}$; hence, by~\eqref{eq:w},
\[
w_k\le W_k:=C_t\sqrt{u_k}\,e^{-cu_k/(2\eps^2)}.
\] As a function of $u$, $\sqrt ue^{-cu/(2\eps^2)}$ is unimodal with maximum $C\eps$, so $\operatorname{TV}(W)\le C_t\eps$ and $W\le C_t\eps$. By~\eqref{eq:F}, $L_N\sup_{k\ge m/2-1}F_k\le C\eps^{-a}$. Hence $L_N\sum_{m/2\le k<m}p_kw_k\le C_t\eps^{1-a}$.

\emph{Exits in $[k_0,m/2)$.} Here $w_k\le\PP_{k,N}(S_m<N)\le W_k:=\exp(-cN^2/\psi(k))$, where $\psi(k):=k/(2a-1)$ if $a>1/2$, and, if $a=1/2$, $\psi(k):=k\log(m/k)$ for $k\le m/e$ and $\psi(k):=m/e$ for $k>m/e$ (note $k\log(m/k)\le m/e$). In both cases $\psi$, hence $W$, is nondecreasing. Apply~\eqref{eq:abel} with $k_1=k_0$, $k_2=\lceil m/2\rceil$, and in the sum use~\eqref{eq:F} and $(k+1)/k\le2$; after an integration by parts and the change of variables $x=sN^2$, with $\widetilde W(s):=W(sN^2)$,
\begin{align*}
L_N\sum_{k=k_0}^{k_2-1}F_k(W_{k+1}-W_k)&\le C\int_{[k_0,k_2]}(N^2/x)^a\,dW(x)\\
&\le C\Bigl[(\eps/2)^{-a}W(k_2)+a\int_0^{\eps/2}s^{-a-1}\,\widetilde W(s)\,ds\Bigr].
\end{align*}
For $a>1/2$, $\widetilde W(s)=e^{-c'/s}$ and the bracket is at most $C\eps^{-a}e^{-c'/\eps}$. For $a=1/2$, $\widetilde W(s)=\exp(-c/\widehat\psi(s))$ with $\widehat\psi(s)=s\log(\eps'/s)\wedge\eps'/e$ and $\eps':=m/N^2\in[\eps-N^{-2},\eps]$. Since $\widehat\psi\le\eps/e$, $\widetilde W(s)\le e^{-ce/(2\eps)}\exp(-c/(2\widehat\psi(s)))$, and the substitution $s=\eps'v$ gives
\begin{align*}
\int_0^{\eps/2}s^{-3/2}\widetilde W(s)\,ds&\le 2\eps^{-1/2}e^{-ce/(2\eps)}\int_0^{1}v^{-3/2}\exp\Bigl(-\frac{c}{2\,(v\log(1/v)\wedge e^{-1})}\Bigr)dv\\
&\le C\eps^{-1/2}e^{-c'/\eps},
\end{align*}
using $\eps'\le\eps\le1$; the last integral is finite because $v\log(1/v)\to0$ as $v\to0$. The boundary term $L_NF_{k_0-1}W_{k_0}$ tends to $0$: for $a>1/2$ it is at most $N^{2a-1}e^{-c'N}$, and for $a=1/2$, since $F\le1$, it is at most
\[
\sqrt{\log N}\,\exp\Bigl(-\frac{c\log N}{4\log(\eps\log N)}\Bigr)\to0 .
\]

\emph{Exits before $k_0$ (only for $a=1/2$).} For $N\le k<k_0$, $w_k\le W_{k_0}$ because $W$ is nondecreasing, so $\sqrt{\log N}\sum_{k<k_0}p_kw_k\le\sqrt{\log N}\,W_{k_0}\to0$ as above.

Collecting the three ranges proves the claim.
\end{proof}

\begin{theorem}[Limit profile for $1/2\le a<1$]\label{thm:profile}
For every $t>0$,
\begin{align*}
&\lim_{N\to\infty}N^{2a-1}\PP(\tau_N>tN^2)=f_a(0)\,\Gamma_a(t)&&\text{if }1/2<a<1,\\
&\lim_{N\to\infty}\sqrt{\log N}\,\PP(\tau_N>tN^2)=\frac{\Gamma_{1/2}(t)}{2\sqrt\pi}&&\text{if }a=1/2.
\end{align*}
\end{theorem}
\begin{proof}
The upper bounds are \cref{thm:upperprofile}. Since \cref{K:LLT} and \cref{K:MT} are two-sided, and since $|z-\mu_m|/\sigma_m\le(N+O(\sqrt m))/\sigma_m\to0$ for $|z|<N$ at $a=1/2$, the proof of \cref{thm:upperprofile} gives the limit
\[
\lim_{N\to\infty}L_NU_\eps(N)=\ell_a\,\eps^{-a}\!\int_{-1}^1\Psi^a_\eps(t,x)\,dx=\ell_a\,t^{-a}\!\int_{-1}^1h^\eps_a(t,y)\,dy\ \ge\ \ell_a\Gamma_a(t),
\]
with $\ell_a=f_a(0)$ for $a>1/2$ and $\ell_{1/2}=1/(2\sqrt\pi)$; for the lower bound on $U_\eps$, drop the strip $(1-\eta)N\le|z|<N$, apply \cref{lem:invariance} on the rest and let $\eta\downarrow0$. The equality is \cref{lem:duality}(i), and the inequality holds because $h^\eps_a\ge h_a$. Since $\PP(\tau_N>tN^2)=U_\eps(N)-\mathcal R_\eps(N)$, \cref{prop:returned} gives $\liminf_NL_N\PP(\tau_N>tN^2)\ge\ell_a\Gamma_a(t)-C_t(\eps^{1-a}+\eps^{-a}e^{-c/\eps})$ for every small $\eps$; let $\eps\downarrow0$.
\end{proof}

\begin{remark}[Comments on the restart argument]\label{rem:returned}
(a) For $1/2<a<1$, \cref{thm:profile} is \cref{cor:scaling}, here obtained from \cref{K:LLT} and elementary estimates, without the change of measure of~\cite{Qin26}. Comparing it with Qin's formula~\eqref{eq:Qin} and \cref{lem:bridge} gives \cref{thm:identity} again, since $\Gamma_a>0$.

(b) The proof of \cref{prop:returned} quantifies a simple heuristic. A path that exits at time $k\le m$ sits at $\pm N$, and the drift $aS_n/n$ pushes it outwards. Exits long before $m$ are therefore suppressed (second case of \cref{lem:drift}); only exits in the last $O(\eps^2N^2)$ steps before $m$ can return (first case), they come back only to depth $O(\eps N)$, and from there they survive up to time $tN^2$ with probability $O(\eps)$ (\cref{lem:nearboundary,lem:depth}).

(c) Only tail bounds on $\tau_N$ are used (\cref{prop:upper,prop:critupper}): the summation by parts~\eqref{eq:abel} avoids any local information on the law of the exit time.
\end{remark}

\section{The critical and diffusive regimes}\label{sec:critical}

\Cref{sec:critlow,sec:critconst} treat the critical case $a=1/2$, and \cref{sec:diffusive} the diffusive case $a<1/2$.

\subsection{Critical regime: tail bounds and moments of order at most $1/2$}\label{sec:critlow}

\begin{lemma}[Critical local estimate]\label{lem:critLLT}
Let $a=1/2$. There are $n_0$ and $0<c_L\le C_L$ such that for $n\ge n_0$: $\sup_k\PP(S_n=k)\le C_L/\sqrt{n\log n}$, and $\PP(S_n=k)\ge c_L/\sqrt{n\log n}$ for $k\in\Lambda_n$ with $|k|\le\sqrt{n\log n}$.
\end{lemma}
\begin{proof}
By \cref{K:MT}, $\PP(S_n=k)=\frac2{\sigma_n}(\varphi((k-\mu_n)/\sigma_n)+o(1))$ uniformly, with $\sigma_n\sim\sqrt{n\log n}$ and $\mu_n=(2q-1)A_n=O(\sqrt n)=o(\sigma_n)$. The upper bound follows from $\varphi\le(2\pi)^{-1/2}$, the lower bound from $\varphi\ge\varphi(2)$ on $|k-\mu_n|\le2\sigma_n$. The upper bound is also~\cite[Lemma~3.3]{Qin26}.
\end{proof}

\begin{remark}[On the local estimate of~\cite{FHM21}]\label{rem:FHM}
An earlier draft of this work derived \cref{lem:critLLT} from the local limit theorem of Fan, Hu and Ma~\cite[Thm.~3]{FHM21}, which covers $p=3/4$ but, as stated, omits the lattice factor $2$ due to $S_n\in\Lambda_n$. Murahara and Tokumitsu~\cite[App.~B]{MT26} point out a more serious gap in the proof of that estimate (a missing factor of order $\sqrt n$ between equations (46) and (47) of~\cite{FHM21}). We therefore rely on~\cite[Thm.~1.1]{MT26}, which includes the lattice normalisation $\sigma_n/2$; our numerics (\cref{sec:numerics}) agree with it.
\end{remark}

\begin{proposition}[Upper bounds at $a=1/2$]\label{prop:critupper}
Let $a=1/2$. There are $C<\infty$ and $N_0$ such that for $N\ge N_0$: $\PP(\tau_N>n)\le CN/\sqrt{n\log N}$ for $n\ge4N^2/\log N$, and $\PP(\tau_N>n)\le C(\log N)^{-1/2}2^{-n/(2N^2)}$ for $n\ge N^2$.
\end{proposition}
These bounds are essentially in~\cite{Qin26} (Lemma~3.3 and Prop.~3.5).
\begin{proof}
For $n\ge4N^2/\log N$ and $N$ large, $\log n\ge\log N$, so by \cref{lem:critLLT}
\[
\PP(\tau_N>n)\le N\sup_k\PP(S_n=k)\le\frac{C_LN}{\sqrt{n\log N}}.
\] The bound for $n\ge N^2$ follows from \cref{lem:restart}.
\end{proof}

\begin{proposition}[Sharp asymptotics in the critical window]\label{prop:critwindow}
Let $a=1/2$ and $\omega_N\to\infty$. Then
\[
\sup_{\omega_NN^2/\log N\le n\le N^2/(\omega_N\log\log N)}\ \Bigl|\frac{\PP(\tau_N>n)}{N/\sqrt{\pi n\log N}}-1\Bigr|\xrightarrow[N\to\infty]{}0 .
\]
\end{proposition}
\begin{proof}
Throughout the window we have $\log n=2\log N+O(\log\log N)$, hence, uniformly,
\[
\sigma_n^2\sim n\log n\sim2n\log N\qquad\text{and}\qquad\sigma_n\ge\sqrt{\omega_N}\,N(1+o(1)).
\] Since $\mu_n=O(\sqrt n)$, every $z$ with $|z|<N$ satisfies $|z-\mu_n|/\sigma_n\to0$ uniformly, and \cref{K:MT} gives, uniformly on $|z|<N$,
\[
\PP(S_n=z)=\frac2{\sigma_n}\bigl((2\pi)^{-1/2}+o(1)\bigr).
\] As $\Lambda_n\cap(-N,N)$ has $N+O(1)$ points,
\[
\PP(\tau_N>n)\le\PP(|S_n|<N)=\frac{2N}{\sqrt{2\pi}\,\sigma_n}(1+o(1))=\frac{N}{\sqrt{\pi n\log N}}(1+o(1)).
\]
For the lower bound let $\eta\in(0,1/2)$. The same computation gives
\[
\PP\bigl(|S_n|<(1-\eta)N\bigr)=(1-\eta)\frac{N}{\sqrt{\pi n\log N}}(1+o(1)).
\] As in the proofs of \cref{lem:initial} and of \cref{thm:critical}(i) below, the Azuma--Hoeffding inequality with $N/A_k-(1-\eta)N/A_n\ge\eta N/A_k$, $A_k\le2\sqrt{k/\pi}$, $\sum_{j=k+1}^nj^{-1}\le\log(n/k)$ and $k\log(n/k)\le n/e$ gives
\begin{align*}
\PP\bigl(\tau_N\le n,\ |S_n|<(1-\eta)N\bigr)&\le\sup_{N\le k\le n}\PP_{k,N}\bigl(S_n<(1-\eta)N\bigr)\\
&\le\exp\Bigl(-\frac{\pi e\,\eta^2}{18}\,\frac{N^2}{n}\Bigr)\le(\log N)^{-\pi e\eta^2\omega_N/18},
\end{align*}
since $N^2/n\ge\omega_N\log\log N$. This is $o((\log N)^{-1/2})$, hence $o(N/\sqrt{n\log N})$ because $n\le N^2$. Let $\eta\downarrow0$.
\end{proof}

\resCritical*

\begin{proof}
\emph{(i)} Let $\delta_0\in(0,\pi e/288]$ and
\[
n_1:=\lceil\delta_0N^2/\log N\rceil,\qquad\eta:=\min\{\sqrt{\delta_0},1/2\},\qquad K:=\lfloor\eta N\rfloor.
\] For $N$ large, $\delta_0N^2\le n_1\log n_1\le3\delta_0N^2$, so every $z\in\Lambda_{n_1}$ with $|z|\le K$ satisfies $|z|\le\sqrt{n_1\log n_1}$ and $u_{n_1}(z)\ge c_L(3\delta_0)^{-1/2}N^{-1}$. As in \cref{lem:initial}, with $A_k\le2\sqrt{k/\pi}$, $A_{m+1}\ge\sqrt{m+1}$ and $\sum_{j=k+1}^{n_1}j^{-1}\le\log(n_1/k)$,
\begin{align*}
\PP_{k,N}(S_{n_1}\le K)&\le\exp\Bigl(-\frac{\pi N^2}{16k}\cdot\frac{2}{9\log(n_1/k)}\Bigr)\le\exp\Bigl(-\frac{\pi e}{72}\frac{N^2}{n_1}\Bigr)\\
&\le N^{-\pi e/(144\delta_0)}\le N^{-2},
\end{align*}
using $k\log(n_1/k)\le n_1/e$ and $n_1\le2\delta_0N^2/\log N$. Hence $v_{n_1}(z)\ge\frac{c_L}{2\sqrt{3\delta_0}}N^{-1}$ for $|z|\le K$. Apply \cref{lem:barrier} (with $a=1/2$) and \cref{lem:comparison} to
\[
g_n:=\frac{c_L}{2\sqrt{3\delta_0}\,N}\,n_1^{1/2}e^{3n_1/K^2}w_n ;
\]
using $n_1^{1/2}\ge\sqrt{\delta_0}N/\sqrt{\log N}$ and $\sum_z\chi(z/K)\1_{\Lambda_n}(z)\ge\frac9{64}K$,
\[
\PP(\tau_N>n)\ge\frac{9K}{64}\cdot\frac{c_L}{2\sqrt3}\cdot\frac{e^{-3n/K^2}}{\sqrt{n\log N}}\ge c\,\frac{N}{\sqrt{n\log N}}\,e^{-12n/(\eta^2N^2)}\qquad(n\ge n_1).
\]

\emph{(ii)} For $r>1/2$, \cref{prop:critupper} gives
\[
\E[\tau_N^r]\le\Bigl(\frac{4N^2}{\log N}\Bigr)^r+\frac{C_LN}{\sqrt{\log N}}\int_0^{N^2}\!rt^{r-3/2}dt+\frac{C}{\sqrt{\log N}}\int_{N^2}^\infty\! rt^{r-1}2^{-t/(2N^2)}dt,
\]
which is $O(N^{2r}/\sqrt{\log N})$, and (i) gives
\[
\E[\tau_N^r]\ge ce^{-12/\eta^2}\frac{N}{\sqrt{\log N}}\int_{n_1}^{N^2}rt^{r-3/2}dt\ge c'\frac{N^{2r}}{\sqrt{\log N}}.
\]

For $r=1/2$, write $\E[\tau_N^{1/2}]=\int_0^\infty\frac12t^{-1/2}\PP(\tau_N>t)\,dt$ and apply \cref{prop:critwindow} with $\omega_N:=\log\log N$, on the window $[t_1,t_2]$ where
\[
t_1:=\frac{\omega_NN^2}{\log N},\qquad t_2:=\frac{N^2}{\omega_N\log\log N}.
\]
Since $\log(t_2/t_1)=\log\log N-3\log\log\log N$, the window contributes
\[
(1+o(1))\frac{N}{\sqrt{\pi\log N}}\int_{t_1}^{t_2}\frac{dt}{2t}=(1+o(1))\frac1{2\sqrt\pi}\,\frac{N\log\log N}{\sqrt{\log N}} .
\]
The range $[0,t_1]$ contributes at most $\sqrt{t_1}=N\sqrt{\log\log N/\log N}$. By \cref{prop:critupper}, the range $[t_2,N^2]$ contributes at most
\[
\frac{CN}{2\sqrt{\log N}}\log\frac{N^2}{t_2}=O\Bigl(\frac{N\log\log\log N}{\sqrt{\log N}}\Bigr),
\]
while the range $[N^2,\infty)$ contributes $O(N/\sqrt{\log N})$. All three contributions are $o(N\log\log N/\sqrt{\log N})$.

For $r<1/2$, by \cref{K:RM} it suffices that $\sup_N\E[(\tau_N/b_N)^{r'}]<\infty$ for some $r'\in(r,1/2)$: by \cref{prop:critupper}, $\PP(\tau_N>sb_N)\le C's^{-1/2}$ for $9\le s\le N^2/b_N$, and the range $t\ge N^2$ contributes $O((\log N)^{r'-1/2})$.
\end{proof}

\subsection{Critical regime: the constant}\label{sec:critconst}

\resCritConst*

\begin{proof}
The tail limit is \cref{thm:profile} with $a=1/2$. For the moments write $\E[\tau_N^r]=N^{2r}\int_0^\infty rt^{r-1}\PP(\tau_N>tN^2)\,dt$. By \cref{prop:critupper},
\[
\sqrt{\log N}\,\PP(\tau_N>tN^2)\le
\begin{cases}Ct^{-1/2},&4/\log N\le t\le1,\\ C2^{-t/2},&t\ge1;\end{cases}
\] for $t<4/\log N$ the left-hand side is at most $\sqrt{\log N}<2t^{-1/2}$. So the function
\[
D(t):=C't^{-1/2}\1_{t\le1}+C2^{-t/2}\1_{t>1}
\]
dominates for all $N$, and $rt^{r-1}D(t)$ is integrable for $r>1/2$. Dominated convergence gives
\[
\sqrt{\log N}\,N^{-2r}\,\E[\tau_N^r]\to\frac1{2\sqrt\pi}\int_0^\infty rt^{r-1}\Gamma_{1/2}(t)\,dt=\frac{J_{1/2,r}}{2\sqrt\pi},
\]
which is finite by \cref{lem:duality}(iii).
\end{proof}

\subsection{The diffusive regime}\label{sec:diffusive}

\begin{proposition}\label{prop:diffusive}
Let $0<p<3/4$, $p\ne1/2$. For every $r>0$, $\E[\tau_N^r]\sim\E[T_p^r]N^{2r}$, where $T_p$ is the exit time from $(-1,1)$ of the centred Gaussian process with covariance $\frac{s}{1-2a}(t/s)^a$, $0<s\le t$.
\end{proposition}
\begin{proof}
By \cref{K:AZ}, $\PP(\tau_N/N^2>s)\le C_3e^{-C_4s}$, so $(\tau_N/N^2)^r$ is uniformly integrable; combine with $\tau_N/N^2\cvlaw T_p$~\cite[Prop.~5.3]{RM26},~\cite{AZ26}.
\end{proof}

\section{Exact numerical computations}\label{sec:numerics}

Because $(S_n)$ is a Markov chain, $v_n$ can be computed exactly (up to rounding) by iterating $v_{n+1}=T^{(N)}_nv_n$, which gives
\[
\E[\tau_N^r]=\sum_{n\ge0}\bigl((n+1)^r-n^r\bigr)\PP(\tau_N>n)
\]
without Monte Carlo error; we stopped when $\PP(\tau_N>n)<10^{-15}$, for $N\in\{25,50,100,200,400\}$. By \cref{thm:identity}, $f_a(0)=\sqrt{\delta/2\pi}\,\lim_nc_n$ with $c_n:=n^{\delta/2}\E^{(a)}[e^{-\delta S_n^2/(2n)}]$, which we computed exactly from the unkilled recursion; $\Gamma_a$ and $J_a$ were obtained from the PDE of \cref{sec:identity} by an implicit finite-difference scheme in logarithmic time on two grids (agreeing to $0.1\%$).

\paragraph{The identity.} The sequence $c_n$ stabilises quickly: for $a=0.6$, $0.75$, $0.9$ it equals $0.8970$, $0.6162$, $0.2537$ at $n=2^{10}$ and $0.8967$, $0.6158$, $0.2535$ at $n=2^{15}$. A Monte Carlo estimate of $\E^{(1-a)}[\mathcal Z_{1024}]$ under the walk with parameter $1-a$ ($2\cdot10^4$ samples) gives $0.8961\pm0.0013$, $0.6147\pm0.0019$, $0.2541\pm0.0011$, in agreement with \cref{lem:com}. The resulting values $f_a(0)=0.15998$, $0.17372$, $0.09046$ agree with the direct but slowly converging estimate $\frac{n^a}2\PP(S_n=s_0)$ from \cref{K:LLT}, which at $n=2^{17}$ gives $0.1646$, $0.17344$, $0.09045$ (Aitken extrapolation: $0.1597$, $0.17371$, $0.09046$).

\paragraph{Exponents.} \Cref{tab:exponents} compares local log-log slopes of $\E[\tau_N^r]$ between $N=200$ and $400$ with the predicted exponents.

\begin{table}[h]
\centering\small
\begin{tabular}{@{}lcccccc@{}}
\toprule
& \multicolumn{2}{c}{$r=a/2$} & \multicolumn{2}{c}{$r=1$} & \multicolumn{2}{c}{$r=2$}\\
\cmidrule(lr){2-3}\cmidrule(lr){4-5}\cmidrule(l){6-7}
$a$ & slope & predicted & slope & predicted & slope & predicted\\
\midrule
$0.5$  & $0.470$ & $1/2$ ($\times\log$) & $1.926$ & $2$ ($\times\log$) & $3.916$ & $4$ ($\times\log$)\\
$0.6$  & $0.514$ & $1/2$ & $1.808$ & $1.8$ & $3.786$ & $3.8$\\
$0.75$ & $0.524$ & $1/2$ & $1.543$ & $1.5$ & $3.503$ & $3.5$\\
$0.9$  & $0.510$ & $1/2$ & $1.242$ & $1.2$ & $3.195$ & $3.2$\\
\bottomrule
\end{tabular}
\caption{Local slopes $\log_2(\E[\tau_{400}^r]/\E[\tau_{200}^r])$ against the exponents $r/a$ ($r<a$) and $2r+1-2a$ ($r>a$); for $a=1/2$ the orders are $b_N^r$, $N^2/\sqrt{\log N}$, $N^4/\sqrt{\log N}$, whose local slopes lie below $2r$.}
\label{tab:exponents}
\end{table}

\begin{figure}[t]
\centering
\includegraphics[width=\textwidth]{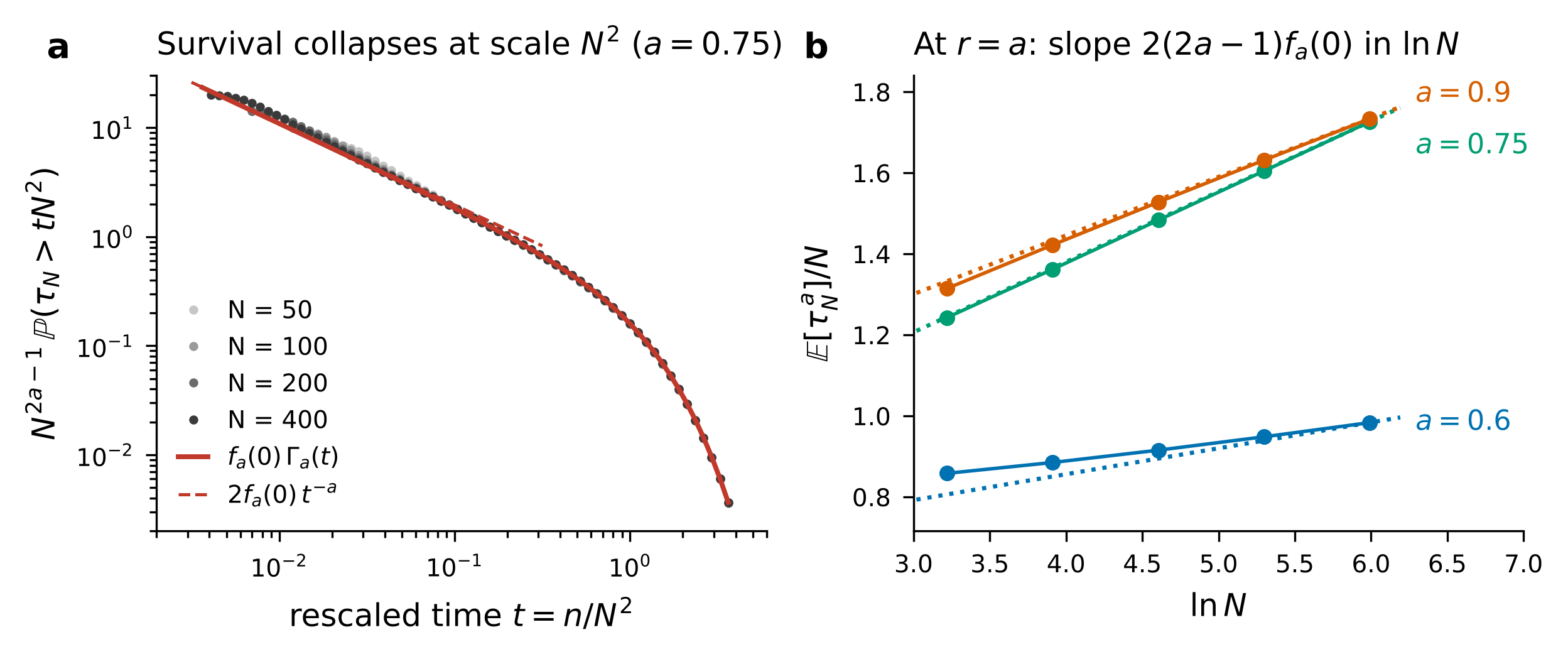}
\caption{Exact computations. (a) The rescaled survival probability $N^{2a-1}\PP(\tau_N>tN^2)$ for $a=0.75$ and $N=50$, $100$, $200$, $400$ (grey, light to dark) and the limit $f_a(0)\Gamma_a(t)$ of \cref{cor:scaling} (solid), which behaves as $2f_a(0)t^{-a}$ as $t\to0$ (dashed; \cref{prop:window}). Points where the survival probability equals $1$ are omitted. (b) $\E[\tau_N^a]/N$ against $\log N$ for $a=0.6$, $0.75$ and $0.9$; dotted lines have the slope $2(2a-1)f_a(0)$ of \cref{thm:moments}(ii).}
\label{fig:escape}
\end{figure}

\paragraph{The threshold $r=a$.} The increments of $\E[\tau_N^a]/N$ per unit of $\log N$ between consecutive $N$ are $0.1721$, $0.1748$, $0.1754$, $0.1752$ for $a=0.75$, against $2(2a-1)f_a(0)=0.1737$; $0.1553$, $0.1522$, $0.1495$, $0.1477$ for $a=0.9$, against $0.1447$; and $0.0387$, $0.0439$, $0.0476$, $0.0506$ for $a=0.6$, against $0.0640$, where convergence is slow (\cref{fig:escape}b).

\paragraph{The scaling limit.} \Cref{tab:constants} compares $N^{2a-1}\PP(\tau_N>tN^2)$ with its limit $f_a(0)\Gamma_a(t)$ (\cref{cor:scaling}). For $a=0.75$ and $0.9$ the agreement at $N=400$ is better than $0.4\%$; for $a=0.6$ the difference decreases with $N$ and is about $4\%$ at $N=400$. The constant $C_{\rm exit}=f_a(0)J_a$ is approached more slowly by $\E[\tau_N]/N^{3-2a}$, because the range $t\lesssim N^{1/a-2}$, where $\PP(\tau_N>tN^2)\approx1$, yields a relative correction of order $N^{-\gamma}$, $\gamma=(2-1/a)(1-a)$; a two-point extrapolation $K(1-cN^{-\gamma})$ from $N=200,400$ gives $1.344$ for $a=0.75$ ($C_{\rm exit}=1.3306$) and $1.804$ for $a=0.9$ ($C_{\rm exit}=1.7775$), and is inconclusive for $a=0.6$ ($0.689$ against $0.7434$).

\begin{table}[h]
\centering\small
\begin{tabular}{@{}lccccc@{}}
\toprule
 & $t=0.1$ & $t=0.2$ & $t=0.5$ & $t=1$ & $t=2$\\
\midrule
\multicolumn{6}{@{}l}{$a=0.6$:\quad $f_a(0)=0.15998$,\ \ $J_a=4.647$,\ \ $C_{\rm exit}=0.7434$}\\
$N=200$ & $1.2086$ & $0.7473$ & $0.3393$ & $0.1413$ & $0.0326$\\
$N=400$ & $1.2002$ & $0.7401$ & $0.3358$ & $0.1399$ & $0.0322$\\
limit & $1.1746$ & $0.7167$ & $0.3241$ & $0.1349$ & $0.0310$\\
\midrule
\multicolumn{6}{@{}l}{$a=0.75$:\quad $f_a(0)=0.17372$,\ \ $J_a=7.659$,\ \ $C_{\rm exit}=1.3306$}\\
$N=200$ & $1.8352$ & $1.0130$ & $0.4091$ & $0.1586$ & $0.0344$\\
$N=400$ & $1.8313$ & $1.0145$ & $0.4100$ & $0.1590$ & $0.0345$\\
limit & $1.8263$ & $1.0150$ & $0.4103$ & $0.1590$ & $0.0344$\\
\midrule
\multicolumn{6}{@{}l}{$a=0.9$:\quad $f_a(0)=0.09046$,\ \ $J_a=19.65$,\ \ $C_{\rm exit}=1.7775$}\\
$N=200$ & $1.3633$ & $0.6862$ & $0.2471$ & $0.0890$ & $0.0181$\\
$N=400$ & $1.3597$ & $0.6861$ & $0.2473$ & $0.0891$ & $0.0181$\\
limit & $1.3567$ & $0.6854$ & $0.2469$ & $0.0889$ & $0.0181$\\
\bottomrule
\end{tabular}
\caption{Exact values of $N^{2a-1}\PP(\tau_N>tN^2)$ and the limit $f_a(0)\Gamma_a(t)$, with $f_a(0)=c_a\sqrt{\delta/2\pi}$ from \cref{thm:identity}.}
\label{tab:constants}
\end{table}

\paragraph{The critical regime.} For $a=1/2$, $\frac{\sqrt{n\log n}}2\PP(S_n=s_0)$ equals $0.3673$, $0.3746$, $0.3794$, $0.3828$, $0.3840$ at $n=2^{10},2^{12},2^{14},2^{16},2^{17}$, slowly approaching $(2\pi)^{-1/2}\approx0.3989$ as predicted by \cref{K:MT} (whose rate at $p=3/4$ is logarithmic). \Cref{tab:critical} compares $\sqrt{\log N}\,\PP(\tau_N>tN^2)$ with its limit $\Gamma_{1/2}(t)/(2\sqrt\pi)$ (\cref{thm:critconst}). The agreement is within $1\%$ for $0.3\le t\le2$ already at $N=100$. An independent Monte Carlo evaluation of $\Gamma_{1/2}$ gives $0.7902$, $0.5141$, $0.2240$, $0.0539$ ($\pm0.0004$) for $t=0.3$, $0.5$, $1$, $2$, within $0.2\%$ of the finite-difference values for $t\le1$ and $0.7\%$ at $t=2$. It uses the logarithmic clock $u=\log(t/s)$, in which the backward process of~\eqref{eq:h} reads $\widehat X_s=e^{-u/2}(x-\sqrt t\,\beta_u)$ for a standard Brownian motion $\beta$, so that $h_{1/2}(t,x)=\PP(|x-\sqrt t\,\beta_u|<e^{u/2}\ \forall u\ge0)$ ($10^6$ paths, with a Brownian-bridge correction for discrete monitoring). At $N=400$ the exact values exceed the limit by $0.2$--$0.6\%$ for $0.3\le t\le1$. At the critical point the corrections are of relative order $1/\log N$ (for instance $\operatorname{Var}(S_n)=nH_n=n(\log n+\gamma+o(1))$ for $q=1/2$, where $H_n$ is the harmonic number and $\gamma$ Euler's constant), and they need not be monotone in $N$; with $\log 400\approx6$, deviations of this size are expected. Near $t=0$ convergence is slower, because $\PP(\tau_N>tN^2)\le1$ while the limit profile behaves as $(\pi t\log N)^{-1/2}$. This also explains the slow convergence of the mean. The ratio $\E[\tau_N]\sqrt{\log N}/N^2$ equals $0.824$, $0.846$, $0.861$, $0.872$, $0.881$ for $N=25,\dots,400$, but $(\kappa-\E[\tau_N]\sqrt{\log N}/N^2)\sqrt{\log N}$ equals $0.357$, $0.351$, $0.348$, $0.348$, $0.348$ with $\kappa=1.0230$, that is,
\[
\frac{\sqrt{\log N}}{N^2}\E[\tau_N]=\kappa-\frac{c}{\sqrt{\log N}}+o\Bigl(\frac1{\sqrt{\log N}}\Bigr),\qquad c\approx0.35 .
\]
Capping the profile at $1$, i.e.\ replacing it by $\min\{\sqrt{\log N},\Gamma_{1/2}(t)/(2\sqrt\pi)\}$, predicts such a correction with $c=1/\pi\approx0.32$; the cap is active for $t\lesssim1/(\pi\log N)$.

\emph{The returned mass.} We also computed $U_\eps(N)$ of~\eqref{eq:U} exactly, for $\eps\in\{0.0125,0.025,0.05,0.1\}$. At $N=400$ and $t=1$ the ratio $\mathcal R_\eps(N)/U_\eps(N)$ is $10^{-11}$, $4\cdot10^{-7}$, $1.2\cdot10^{-4}$, $3.5\cdot10^{-3}$. This is consistent with \cref{prop:returned}.

\begin{table}[h]
\centering\small
\begin{tabular}{@{}lcccccc@{}}
\toprule
$t$ & $0.1$ & $0.2$ & $0.3$ & $0.5$ & $1$ & $2$\\
\midrule
$N=100$ & $1.5074$ & $1.0348$ & $0.7851$ & $0.5125$ & $0.2236$ & $0.0538$\\
$N=400$ & $1.5408$ & $1.0460$ & $0.7917$ & $0.5163$ & $0.2253$ & $0.0542$\\
$\Gamma_{1/2}(t)/(2\sqrt\pi)$ & $1.6272$ & $1.0547$ & $0.7905$ & $0.5137$ & $0.2236$ & $0.0543$\\
\bottomrule
\end{tabular}
\caption{The critical case $a=1/2$. Exact values of the rescaled survival probability $\sqrt{\log N}\,\PP(\tau_N>tN^2)$, and its limit (\cref{thm:critconst}). The profile is computed from the PDE of \cref{sec:identity}; an independent Monte Carlo evaluation agrees with it to within $0.2\%$ for $t\le1$, and to within $0.7\%$ at $t=2$.}
\label{tab:critical}
\end{table}

\section{Discussion and open questions}\label{sec:discussion}

\subsection{The shape of the tail}\label{sec:tailshape}
For $a\ge1/2$, $\PP(\tau_N>N^2)\to0$ (as $N^{1-2a}$, resp.\ $(\log N)^{-1/2}$), so a lower bound $C_1e^{-C_2t/N^2}$ with $C_1$ independent of $N$ cannot hold on the whole range $t\ge N^2$, in contrast with~\cite[Thm.~1]{AZ26} for $p<3/4$. Such a bound does hold for $t\ge TN^3$, as proved in~\cite{CGP26} for the Poissonised walk: there the factor $N^{1-2a}$ can be absorbed in the exponential. \Cref{thm:tail,prop:upper,cor:scaling} give the complete shape: $\PP(\tau_N>n)\asymp Nn^{-a}$ for $N^{1/a}\le n\le N^2$ and $N^{1-2a}e^{-\Theta(n/N^2)}$ beyond.

\subsection{Open questions}\label{sec:open}

\begin{remark}[Crossover at $a\downarrow1/2$]\label{rem:crossover}
As $a\downarrow1/2$, for $q=1$, the second moment $\E[W^2]=1/((2a-1)\Gamma(2a))$ tends to infinity while $\E[W]=1/\Gamma(1+a)$ stays bounded, and $W$ is expected to become approximately Gaussian, so that $f_a(0)\approx\sqrt{(2a-1)/(2\pi)}$; equivalently, by \cref{thm:identity}, $c_a\to1$. If moreover $J_a\to J_{1/2}$, then
\[
C_{\rm exit}N^{3-2a}\approx\sqrt{\frac{2a-1}{2\pi}}\;J_{1/2}\,N^2e^{-(2a-1)\log N},
\]
which is of order $N^2/\sqrt{\log N}$ when $(2a-1)\log N$ is of order one. This suggests a crossover function of $(2a-1)\log N$ linking \cref{thm:moments} with \cref{thm:critconst}.
\end{remark}

\begin{question}[The constants $f_a(0)$ and $c_a$]
Is there a closed form for $f_a(0)$, equivalently for $c_a=\E^{(1-a)}[\mathcal Z_\infty]$? The moments of $W$ satisfy an explicit recursion~\cite{GLR26}, the tails of its density are known~\cite{GLRS25}, and the shape of the density near the origin was studied in~\cite{Pem26}, but no formula for $f_a(0)$ is known. By \cref{thm:moments}(ii) and~\cite{Tri26}, $f_a(0)$ governs two natural observables: $\E[\tau_N^a]$ and the last return to $0$.
\end{question}

\begin{question}[Cover time at criticality]
For the cover time $\tau_{\rm cov}$ of the discrete torus of size $L$ at $p=3/4$, Qin asks whether $\sqrt{\log L}\,\E[\tau_{\rm cov}]/L^2$ converges, and notes that a limit profile for $\sqrt{\log L}\,\PP(\tau_{\rm cov}>\lfloor L^2t\rfloor)$, $t>0$, would suffice~\cite[Question~1]{Qin26}. \Cref{thm:critconst} answers the analogous question for the escape time. For the cover time the constraint bears on the range of the walk rather than on $|S_n|$; whether the restart argument, and in particular the control of the returned mass, extends to this constraint is open.
\end{question}

\begin{question}[Second-order terms]
Determine the correction to $\E[\tau_N]\sim C_{\rm exit}N^{3-2a}$. The numerics suggest a relative correction of order $N^{-(2-1/a)(1-a)}$ coming from the window $n\lesssim N^{1/a}$.
\end{question}

\begin{question}[Interacting elephants]\label{q:interacting}
For the two interacting elephants of Aguech and Qin~\cite{AQ26}, Aguech, Shibata and Shirai~\cite{ASS26} prove convergence of all moments of the first separation time $\sigma_c$ when the difference process is diffusive. When $1/4<\alpha_1\alpha_2<1$, unless $\alpha_1=\alpha_2>0$, the difference has a nonzero component on the growing mode, with exponent $\beta=\sqrt{\alpha_1\alpha_2}$. The difference alone is not Markov, but the pair $(S^{(1)}_n,S^{(2)}_n)$ is a time-inhomogeneous Markov chain on $\Z^2$, and $\sigma_c$ is its exit time from a strip.

In a companion note~\cite{Com26} we prove the following. The growing mode, normalised by $n^\beta$, converges almost surely to a non-degenerate limit $L_\infty$, and $\sigma_c/c^{1/\beta}$ converges almost surely to $(2/|d_+L_\infty|)^{1/\beta}$ on $\{L_\infty\ne0\}$, for an explicit constant $d_+\ne0$. The restart method of \cref{sec:restart} extends, with one change. Lebesgue measure is natural only along the growing direction, while the walk at time $\eps c^2$ has a Gaussian law in the decaying direction. Time reversal is therefore replaced by translation invariance in the limit variable of the growing mode, which gives an explicit Lebesgue representation of the limit profile $\Gamma_A$; in dimension one it reduces to \cref{lem:duality}. Under a local limit hypothesis for the pair, the two-dimensional analogue of~\cref{K:LLT}, this yields
\[
\limsup_{c\to\infty}c^{2\beta-1}\PP(\sigma_c>tc^2)\le f_L(0)\,\Gamma_A(t),
\]
where $f_L$ is the density of $L_\infty$. For $(\alpha_1,\alpha_2)=(0.9,0.5)$, exact computations up to $c=80$ and independent estimates of $f_L(0)$ and $\Gamma_A$ agree with the conjectured equality: the ratio increases monotonically in $c$ and reaches $0.89$--$0.98$ at $c=80$. This suggests $\E[\sigma_c]\asymp c^{3-2\beta}$ in the superdiffusive case and $\asymp c^2/\sqrt{\log c}$ in the critical case $\alpha_1\alpha_2=1/4$. The open problems are the local limit theorem for the pair and the matching lower bound. For the latter, the control of the returned mass (\cref{prop:returned}) is the natural candidate, but it uses the comparison of $|S_n|$ with a simple random walk, which has no immediate analogue for the pair; the barrier method does not transfer directly either, because the reinforcement matrix has trace $0$.
\end{question}

\begin{question}[Higher dimensions and fluctuations]
For the multidimensional ERW~\cite{BL19,Ber22,Qin25}, study the exit time from balls; Qin~\cite{Qin26} treats cover times of tori. Heuristically $\PP(\tau_N>n)\asymp(Nn^{-a})^d$ in the window, so the moment threshold would be at $r=ad$. In dimension one, describe the fluctuations of $\tau_N$ around $(N/|W|)^{1/a}$ using the Gaussian fluctuations of $S_n-Wn^a$~\cite{KT19,Tok26}.
\end{question}

\section*{Acknowledgements}
The author thanks Rafik Aguech for many discussions on elephant random walks, in particular during his stay as a visiting professor at MODAL'X, Université Paris Nanterre. 
\section*{Data availability}
No datasets were analysed in this study. The numerical results reported in \cref{sec:numerics} were generated with the codes described there (exact recursions in C, finite-difference and Monte Carlo computations in Python); these codes and their numerical outputs are available from the author on request.

\end{document}